# Optimal Threshold Policies for Online Matching with Nested Classes of Vertices: Allocation Applications in Last-Mile Delivery and Revenue Management

Amir Ahmadi-Javid[1] and Mahdi Mohammadi

*Department of Industrial Engineering & Management Systems, Amirkabir University of Technology, Tehran, Iran*

**Abstract.** This paper introduces and analyzes an online weighted matching problem under adversarial inputs on a graph with $k$ nested classes of offline resource vertices. Each arriving demand vertex belongs to a known class and must either be rejected or assigned to a resource vertex of the same or a higher class, without knowledge of future arrivals. The profit generated by an assignment is positive, depends only on the arriving vertex’s class, and is strictly increasing with the class level. The problem is motivated by online resource allocation applications, such as parcel delivery through automated lockers with compartments of $k$ different sizes, where arriving requests can be assigned to compartments of their own size or larger. First, closed-form lower and upper bounds on the optimal competitive ratio against an oblivious adversary are derived. The lower bound is established through a greedy first-fit policy, which guarantees a strictly positive fraction of the offline optimal profit for every arrival sequence. The upper bound is obtained by constructing adversarial arrival sequences consisting of capacity-saturating blocks of requests arranged in increasing order of class. Next, deterministic and randomized cumulative-threshold (CT) policies are considered as mechanisms for regulating the assignment of requests to higher-class resource vertices. It is proved that deterministic CT policies are optimal among all deterministic online algorithms. Furthermore, a mixed-integer linear programming model is developed to identify optimal deterministic CT policies based on a shortest-path analysis. The optimal value of the linear programming relaxation of this model coincides with the upper bound on the competitive ratio, while its additive integrality gap is shown to equal the improvement in the competitive ratio achievable through randomization. In particular, the upper bound is always attained by an optimal randomized CT policy that selects one of at most $k$ predetermined threshold matrices before the first arrival. When all resource vertices belong to the highest class, the resulting problem reduces to the classical single-leg revenue management problem studied by Ball and Queyranne (2009). For this special case, Lan et al. (2008) proposed a randomized rounding procedure for attaining the optimal competitive ratio. A comparative analysis establishes that our optimal randomized CT policy always induces a valid solution to the system of equations underlying their randomized procedure. However, it is shown that their procedure may yield strictly suboptimal randomized policies. Furthermore, their procedure cannot be directly extended to the nested compatibility setting while preserving optimality. An additional structural result establishes that, for a fixed total number of resource vertices and fixed profits, the minimum achievable optimal competitive ratio is attained when all resource vertices belong to the highest class. A general formulation and a logic-based Benders decomposition method are developed for the more general setting of arbitrary positive profit values, which may be relevant to applications such as hotel revenue management. Under strictly increasing profits, the equivalence of the general and compact formulations is established, and their computational performance is compared. Finally, deterministic and randomized CT policies, and their dynamic counterparts are compared through numerical experiments to assess their performance and robustness under various stochastic arrival scenarios.

**Keywords:** Online weighted matching; Online resource allocation; Graph theory; Adversarial competitive analysis; Randomized threshold policies; Single-leg revenue management; Automated parcel lockers.

[1] Corresponding author’s email address: *ahmadi_javid@aut.ac.ir*

An earlier version of this manuscript, bearing the same title, was submitted to a reputable journal on *January 11, 2026*. The present version has been revised in response to the reviewers’ comments and suggestions and substantially extends both the theoretical results and the computational analysis.

# 1. Introduction

The allocation of parcels to automated lockers with compartments of different sizes gives rise to an online weighted bipartite matching problem with nested classes of vertices. Each parcel can be assigned to any available compartment of its own size or a larger size. Assigning a parcel to a larger compartment generates an immediate profit but may preclude a more profitable assignment later in the arrival sequence.

Consider the parcel locker in Figure 1. Suppose that only one medium and one large compartment remain available when a small parcel arrives. Assigning the small parcel to the medium compartment leaves only the large compartment for a subsequent medium parcel. Accepting both parcels would then preclude the acceptance of a large parcel. On the other hand, rejecting the small parcel would leave both compartments unused if no further parcels arrived.

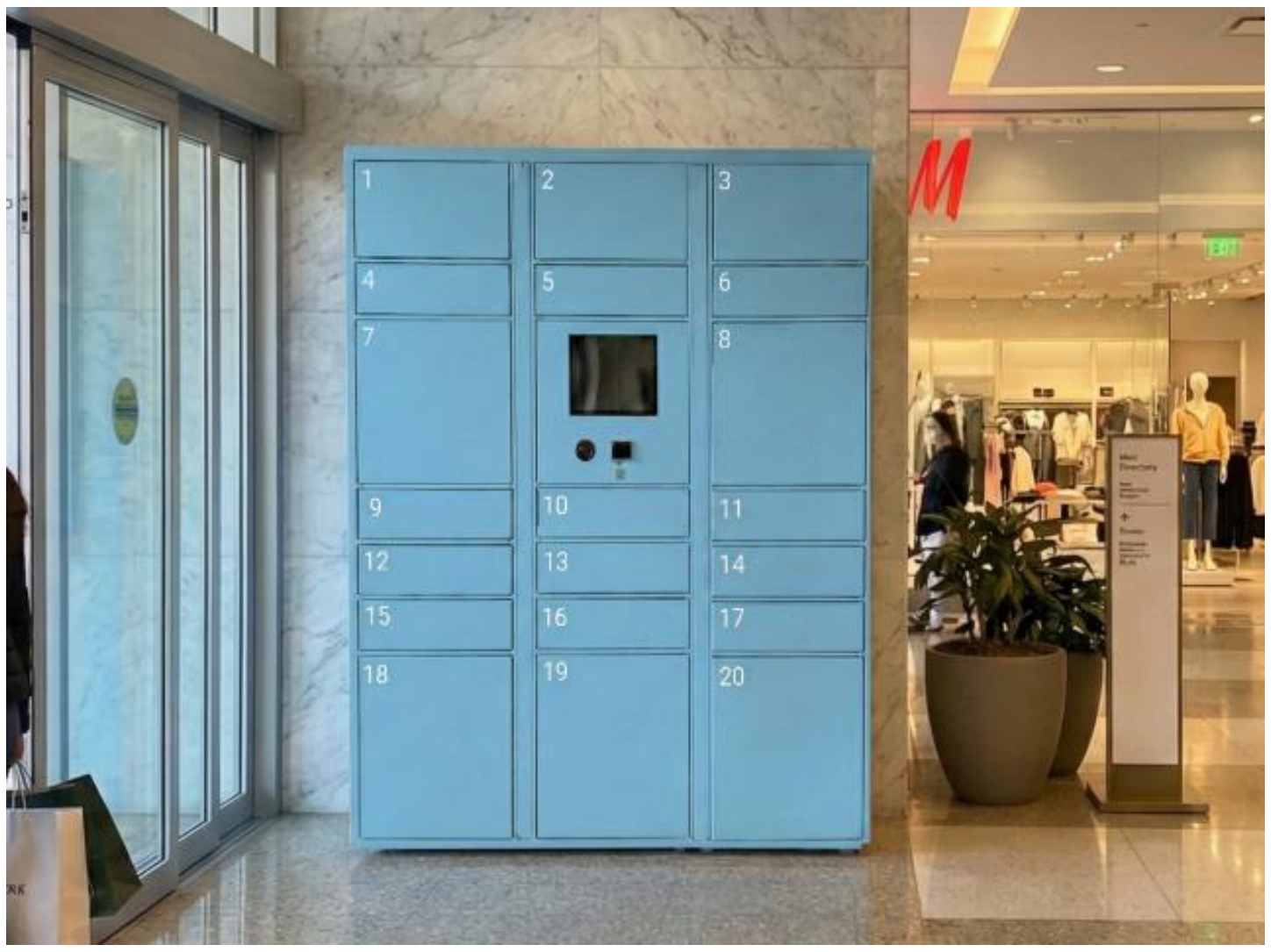

**Figure 1.** A parcel locker with twenty compartments in three size classes.

## 1.1. Motivating applications

In automated parcel locker systems (Rohmer & Gendron, 2020), the availability of compartments depends on parcel pickup times (Sailer et al., 2026). Consider an allocation horizon during which deposited parcels remain in their assigned compartments. Each accepted parcel thus occupies one compartment for the remainder of the horizon. The profit associated with a parcel is assumed to increase with its size and to be independent of the size of the compartment to which it is assigned.

A closely related allocation problem arises in single-leg revenue management, where requests associated with different fares compete for a common pool of seats. Each accepted request consumes one seat, irrespective of its fare. In automated parcel locker systems, however, the set of compatible compartments becomes progressively smaller as parcel size increases. Single-leg revenue management therefore corresponds to the special case in which all compartments can accommodate parcels of every size.

The consequences of uncertainty regarding future arrivals can be quantified through a simple example. Consider a locker with one small, three medium, and one large compartment, with profits of 100, 200, and 400 for small, medium, and large parcels, respectively. If only five small parcels arrive, accepting all five yields an optimal profit of 500. If four medium parcels and one large parcel subsequently arrive, the same decisions yield only 45.45% of the offline optimal profit of 1,100. Conversely, assigning the first small parcel to the small compartment and rejecting the remaining four preserves sufficient capacity to attain the offline optimum in the latter case but yields only 20% of the offline optimal profit in the former. This example motivates the design of allocation policies that maximize the fraction of the offline optimal profit guaranteed across all possible arrival sequences.

## 1.2. Main results and contributions

Threshold policies provide a natural means of preserving capacity for more profitable requests. Their optimality has been established in several settings, including production control in failure-prone manufacturing systems (Ahmadi-Javid & Malhamé, 2015; Akella & Kumar, 1986) and online resource allocation (Ball & Queyranne, 2009; Cao et al., 2020). In the present setting, a cumulative-threshold (CT) policy regulates the occupancy of higher resource classes by smaller requests. Each request is assigned to its own class whenever possible. Otherwise, it is assigned to the lowest-indexed compatible class whose occupancy is below the threshold for that request size. If no such class exists, the request is rejected. A randomized cumulative-threshold (RCT) policy selects a threshold matrix before the first arrival and retains it throughout the sequence.

An attractive feature of these policies is that their implementation requires only the current occupancy of each resource class and a predetermined threshold matrix. A key question is whether this simplicity comes at the expense of competitive performance? The results of this paper establish that this simplicity come at the expense of competitive performance sacrifice is necessary for either deterministic or randomized online decisions.

**Deterministic decisions.** For every fixed CT policy, a worst-case arrival sequence consists of blocks of requests in increasing order of size. Each block contains as many requests as there are resource units compatible with that size. This characterization allows a proposed competitive guarantee to be verified through a shortest-path calculation without enumerating all combinations of blocks. More importantly, CT policies attain the optimal competitive ratio among all deterministic online algorithms, including those whose decisions depend on the entire arrival history. Both verifying a prescribed guarantee and constructing thresholds that attain it, whenever possible, require $O(k^2)$ arithmetic operations, where $k$ is the number of resource classes.

**Randomization.** The optimal competitive ratio among all randomized online algorithms against an oblivious adversary admits a closed-form expression. A single random draw before arrivals begin suffices to attain this ratio by selecting one of at most $k$ threshold matrices. This bound is tight even when the deterministic policies over which randomization takes place are unrestricted. In the five-compartment example of Section 1.1, randomization raises the optimal competitive ratio from $3/5$ to $2/3$. More generally, the improvement attributable to randomization equals the additive integrality gap of a compact mixed-integer linear programming formulation.

**Resource flexibility.** Answering whether replacing small compartments with larger ones improves the competitive guarantee. In the five-compartment example, replacing all compartments with large ones reduces the optimal randomized competitive ratio from $2/3$ to $1/2$. More generally, for any fixed total capacity and strictly increasing request profits, the optimal randomized competitive ratio is minimized when all resource units belong to the most flexible class, corresponding to classical single-leg revenue management. A lower competitive ratio does not necessarily imply a lower absolute profit, since greater flexibility can also increase the offline optimal profit against which online performance is measured. Nevertheless, increasing the flexibility of individual resource units can improve the competitive ratio. Section 5 establishes necessary and sufficient conditions for such an improvement when capacity is transferred between adjacent classes.

**Dynamic threshold policies.** The CT and RCT policies retain their threshold matrices throughout the arrival sequence. A natural alternative is to reoptimize the thresholds after each acceptance based on the remaining capacity of each resource class. The dynamic counterparts of both policies are introduced, and their performance under stochastic demand is compared with that of their static counterparts.

## 1.3. Related literature

Bipartite matching models the assignment of requests to compatible resources. Given the entire graph, the Hopcroft–Karp algorithm finds a maximum-cardinality matching (Hopcroft & Karp, 1973), and the Hungarian method solves the assignment problem (Kuhn, 1955).

In many applications, however, assignments must be made as requests arrive. Examples include assigning patients to hospital beds (Thomas et al., 2013), matching riders to drivers (Dickerson et al., 2021), and allocating volunteers to service opportunities (Manshadi et al., 2025). In online bipartite matching, the resources are known in advance, but each arriving request must be matched or rejected immediately and irrevocably. Competitive analysis (Sleator & Tarjan, 1985) offers one way to assess the cost of making such decisions without advance information.

For maximum-cardinality matching under adversarial arrivals, Karp et al. (1990) established the optimal competitive ratio of $1 - 1/e$ for the randomized Ranking algorithm. Subsequent work examined independent arrivals from a common known distribution (Feldman, Mehta, et al., 2009) and uniformly random arrival orders (Mahdian & Yan, 2011; Karande et al., 2011). When each resource can serve up to $b$ requests, the problem becomes online bipartite $b$-matching with uniform capacities. Kalyanasundaram and Pruhs (2000) proved the optimality of Balance among deterministic algorithms for this problem.

These cardinality guarantees need not carry over to profit maximization. With arbitrary edge weights and adversarial arrivals, no online algorithm guarantees a positive constant fraction of offline optimal profit (Aggarwal et al., 2011). Such guarantees are possible with weights on offline vertices (Aggarwal et al., 2011) or under a uniformly random arrival order (Kesselheim et al., 2013). In secretary matching on general weighted graphs, all vertices arrive in uniformly random order and each may be matched upon arrival to an earlier unmatched neighbor. Ezra et al. (2025) established a tight competitive ratio of $5/12$ for this problem.

For capacitated weighted matching, the guarantee also depends on how assignments consume capacity. In AdWords, an advertiser’s bid for a query determines both revenue and budget consumption. For bids small relative to budgets, Mehta et al. (2007) obtained the asymptotically optimal ratio of $1 - 1/e$. In Display Ads, each opportunity to display an advertisement has an advertiser-specific value. Under free disposal, only the most valuable assignments up to each advertiser’s quota count toward revenue. Feldman, Korula, et al. (2009) obtained a ratio of $1/2$ for a greedy algorithm and a guarantee approaching $1 - 1/e$ as quotas increase.

The problem differs from classical online vertex-weighted matching in that profits are associated with arriving requests rather than resources. Aggregating interchangeable resource units within classes yields an online bipartite $b$-matching problem with nested neighborhoods. Unlike AdWords and Display Ads, each assignment consumes exactly one unit of capacity, independently of its profit, and cannot subsequently be displaced. Consequently, the competitive guarantees established for these problems do not apply directly.

Another stream of related research examines the competitive performance of threshold policies in online resource allocation. Cao et al. (2020) studied one-way trading, in which a limited budget is exchanged at sequentially revealed exchange rates, and online knapsack problems, in which arriving items of different weights and values must be accepted or rejected subject to a capacity constraint. They established the competitive optimality of utilization-dependent threshold policies, assuming negligible item weights relative to knapsack capacity in the latter problem. Tan et al. (2025) studied online selection with convex production costs, in which buyers arrive sequentially and offer different prices, while the marginal cost of producing an additional unit is nondecreasing. They established the optimality of threshold policies among all deterministic online algorithms and their asymptotic optimality among randomized online algorithms as production capacity increases.

A different form of threshold policy is considered by Ma, Simchi-Levi, and Zhao (2026) for online unit-density knapsack problems. In their model, the size of an accepted order determines both the capacity it consumes and the profit it earns. A threshold specifies the minimum acceptable order size. In the present setting, a request occupies one resource unit regardless of its profit, and a threshold specifies the maximum occupancy of a particular resource class below which a request of a given size may be admitted. Moreover, whereas Ma et al. (2026) establish optimality within the family of randomized size-threshold policies for a single knapsack, the cumulative-threshold policies considered in this paper attain the unrestricted optimum in both the deterministic and randomized settings.

When an assignment commits a unit for the entire horizon, accepting a request may preclude a more profitable match. In revenue management, the decision to reserve capacity for future demand becomes more complex when higher classes can substitute for lower ones. Approaches to this problem include dynamic capacity controls (Shumsky & Zhang, 2009; Yu et al., 2015), dynamic programming decompositions (Steinhardt & Gönsch, 2012), and extensions of the expected marginal seat revenue approach (Gönsch et al., 2013).

With limited demand information, Ball and Queyranne (2009) established the optimal competitive ratio for continuous single-leg booking with multiple fares. Under stochastic demand, Brumelle and McGill (1993) established the optimality of fixed booking limits for single-leg revenue management when lower-fare requests precede higher-fare requests. Lan et al. (2008, Proposition 4) showed that randomized booking controls attain the same ratio for indivisible units as a special case of their analysis with demand bounds. Related work examines single-leg dynamic pricing (Ma et al., 2021).

The single-leg model provides a benchmark for isolating the effect of compatibility. In a single pool, any fare can use any remaining seat. With several nested classes, the capacity available to a request depends on its size. For example, an arrival sequence that starts with medium parcels leaves all small compartments outside the allocation problem, even if those compartments account for most of the total capacity. Section 5 relates the resulting guarantee to the single-leg expression and identifies when a transfer of capacity between adjacent classes improves that guarantee.

The remainder of the paper is organized as follows. Section 2 defines the online matching problem, introduces cumulative-threshold policies, and establishes universal competitive bounds. Sections 3 and 4 develop optimal deterministic and randomized policies, respectively. Section 5 examines single-leg revenue management as a special case and investigates the effects of resource flexibility and profit heterogeneity. Section 6 presents the numerical experiments, compares the performance of static and dynamic threshold policies under stochastic demand, and discusses the managerial implications of the results. Section 7 concludes the paper. The appendices provide alternative mathematical programming formulations, decomposition methods, an extension to arbitrary positive profits, and supplementary numerical results.

# 2. Online matching with nested compatibility

The applications discussed in Section 1 share a common structural property. Every resource unit compatible with a given request is also compatible with any less profitable request. Consequently, the sets of compatible resource units are nested. This section formalizes the resulting online weighted bipartite matching problem, introduces deterministic and randomized cumulative-threshold policies and their dynamic counterparts, and establishes the offline benchmark and universal bounds on competitive performance.

## 2.1. Problem description

The offline vertices of a bipartite graph represent individual resource units partitioned into $k \geq 1$ ordered classes. Class $j$ contains $c_j$ interchangeable units, where each $c_j$ is a nonnegative integer. Without loss of generality, assume $c_k > 0$, since trailing zero-capacity classes and requests of the corresponding sizes can be omitted. Let $C_i$ denote the total capacity of classes $i$ through $k$, $N$ the total capacity and $L_i = N - C_i$ the total capacity of classes preceding class $i$.

$$C_i = \sum_{j=i}^{k} c_j, \quad C_{k+1} = 0, \quad N = C_1. \tag{1}$$

Each request of size $i \in \{1, \ldots, k\}$ is represented by an online vertex adjacent to all resource units in classes $i, \ldots, k$. Its neighborhood therefore contains $C_i$ vertices. For any $i < h$, the neighborhood of a request of size $h$ is contained in that of a request of size $i$.

The capacity vector $\boldsymbol{c} = (c_1, \ldots, c_k)$ and the profit vector $\boldsymbol{\pi} = (\pi_1, \ldots, \pi_k)$ are known in advance, where $0 < \pi_1 < \cdots < \pi_k$. Requests arrive sequentially according to a finite sequence $r = s_1, \ldots, s_m$, where $s_t \in \{1, \ldots, k\}$ denotes the size of the $t_{\text{th}}$ request. Upon arrival, each request must either be rejected, yielding zero profit, or be immediately assigned to an available compatible resource unit, yielding a profit of $\pi_{s_t}$. All decisions are irrevocable. Occupied units remain unavailable, and no new units are added. Neither the number of requests $m$ nor the sizes of future requests are announced.

An online algorithm may base its decisions on the current request, the entire observed history, and its own random choices. The objective is to maximize the total profit earned from accepted requests. A central decision in this setting is how much capacity in each resource class should be made available to smaller requests. The following subsection introduces threshold-based policies for regulating these assignments.

**Example 1 (Five compartments).** In the locker introduced in Section 1, $\boldsymbol{c} = (1,3,1)$ and $\boldsymbol{\pi} = (100,200,400)$. Thus $\boldsymbol{C} = (5,4,1)$ and $(L_1, L_2, L_3) = (0,1,4)$. Positions 2 through 4 correspond to medium compartments. A medium parcel can be assigned to any of positions 2 through 5, whereas a large parcel can be assigned only to position 5.

## 2.2. Threshold policies

First-fit (FF) assigns each request to the lowest-indexed compatible class with a free unit. Under cumulative-threshold (CT) policies, admission to a higher resource class depends on its total occupancy, irrespective of the sizes of previously assigned requests. Let $x_j(t)$ denote the number of occupied units in class $j$ immediately before arrival $t$. A deterministic CT policy is specified by a square matrix $\Theta = (\theta_{i,j})$ in the set $\mathcal{T}^{\mathrm{CT}}$ of integer matrices of order $k$ satisfying

$$0 = \theta_{0,j} \leq \theta_{1,j} \leq \cdots \leq \theta_{j,j} = c_j, \qquad j = 1, \ldots, k. \tag{2}$$

Entries with $i > j$ are set to zero by convention. For a request of size $i$, an eligible class is a class $j \geq i$ satisfying $x_j(t) < \theta_{i,j}$. The policy selects the eligible class with the smallest index and rejects the request if none exists. Since $\theta_{i,i} = c_i$, any free unit in the request’s own class takes precedence over assignment to a higher class. Every assignment to class $j$ increases its occupancy by one, irrespective of the size admitted.

For example, each medium parcel assigned to a medium compartment increases the occupancy of the medium class by one. This assignment therefore affects the eligibility of the medium class for subsequent small parcels, even if no small parcel has yet been assigned to this class.

**Example 1 (continued).** Consider the following threshold matrix for the five compartments in Example 1.

$$\Theta = \begin{pmatrix} 1 & 2 & 0 \\ 0 & 3 & 1 \\ 0 & 0 & 1 \end{pmatrix}. \tag{3}$$

Figure 2 illustrates the matching decisions under this CT policy for the first seven arrivals. The offline vertices in $U$ represent the five compartments, whereas the online vertices in $V$ represent the sequentially arriving parcels. The first three small parcels occupy the small compartment and two medium compartments, respectively. The fourth and fifth small parcels are rejected despite the availability of two compatible compartments, since $\theta_{1,2} = 2$ and $\theta_{1,3} = 0$. The next two medium parcels are assigned to the remaining medium compartment and the large compartment, respectively. If $\theta_{2,3} = 0$, the large compartment would remain available exclusively for a large parcel.

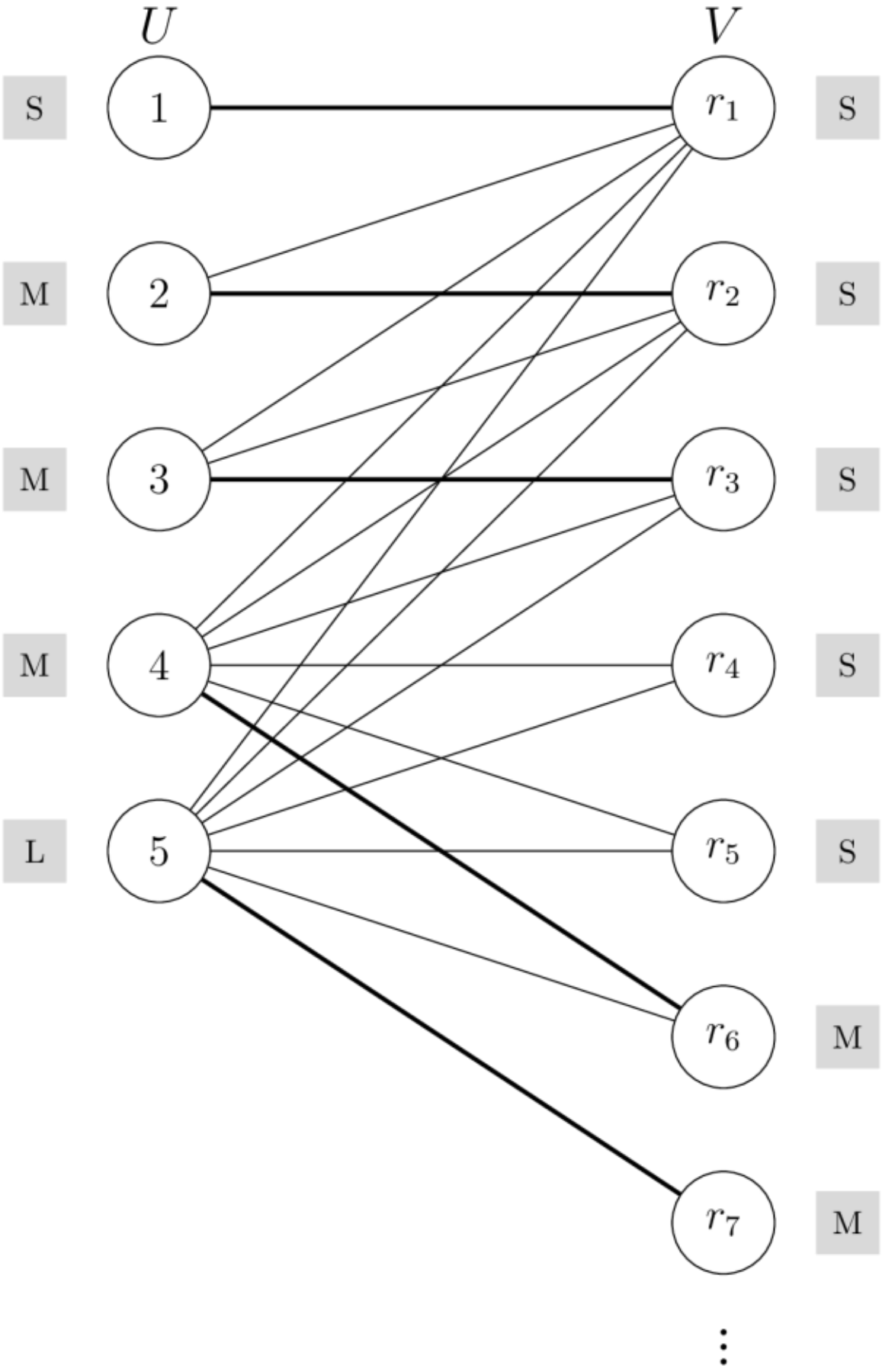

**Figure 2.** Matching decisions under the CT policy in Example 1. Thin edges indicate compatible units available at each arrival, and thick edges indicate realized matches.

Cumulative-threshold policies can also be randomized. A randomized cumulative-threshold (RCT) policy is specified by a probability distribution $\boldsymbol{p}$ on $\mathcal{T}^{\mathrm{CT}}$. It draws a matrix $\Theta$ independently of the input before the first arrival and uses it throughout the sequence.

Under both CT and RCT policies, the threshold matrix remains unchanged throughout the arrival sequence, whereas the occupancy of each resource class is updated after every acceptance. A natural alternative is to reoptimize the thresholds whenever the available capacity changes. For example, after a small parcel is assigned to a medium compartment, the remaining free compartments can be regarded as a new parcel locker for which the thresholds are optimized anew. After each acceptance, the dynamic CT (DCT) policy determines an optimal deterministic threshold matrix for the remaining capacities, whereas the dynamic RCT (DRCT) policy independently draws a new threshold matrix from an optimal probability distribution for the remaining capacities. Both policies reset the occupancy counts to zero relative to the remaining capacities and retain the current threshold matrix after a rejection. In both cases, re-optimization is performed independently of the profit accumulated from previous assignments. Before each re-optimization, trailing zero-capacity classes are omitted from the residual problem. Requests exceeding the largest remaining resource class are rejected, and the process terminates when all resource units have been occupied.

## 2.3. Offline optimal matching and competitive analysis

The nested compatibility structure, together with the assumption of strictly increasing request profits, allows an offline optimal matching to be constructed by processing requests in nonincreasing order of size. Let $n_i(r)$ denote the number of size-$i$ requests in $r$. To characterize this profit, let $M(h)$ denote the number of matched requests of size at least $h$ in any feasible matching. Set $\pi_0 = 0$ and define the profit increment $g_h = \pi_h - \pi_{h-1}$. A size-$i$ match contributes to $M(h)$ for every $h \leq i$, so its increments sum to $\pi_i$. Total profit is therefore

$$\sum_{h=1}^{k} g_h \, M(h). \tag{4}$$

Let $K_r(h)$ be the largest possible value of $M(h)$. Procedure 1 attains these maxima simultaneously. Its output $a_i$ counts the requests of size $i$ selected for service.

**Procedure 1. Offline optimal matching**

**Input:** Capacities $\boldsymbol{c} = (c_1, \ldots, c_k)$ and requests $r = (s_1, \ldots, s_m)$.

**Output:** The accepted counts $\boldsymbol{a} = (a_1, \ldots, a_k)$.

```
Initialize $d_j = c_j$ for every class and $a_i = 0$ for every size.
for $i = k, k - 1, \ldots, 1$ do
    for each of the $n_i(r)$ requests of size $i$ do
        Find the smallest $j \geq i$ with $d_j > 0$.
        if no such class exists then
            Skip the request.
        else
            Assign it to $j$, set $a_i \leftarrow a_i + 1$ and $d_j \leftarrow d_j - 1$.
        end if
    end for
end for
```

To see why Procedure 1 attains all the maxima simultaneously, suppose that it has already matched $K_r(h + 1)$ requests of sizes greater than $h$. Each of these requests occupies one of the $C_h$ units compatible with size $h$. The procedure can therefore match exactly $\min\{n_h(r), C_h - K_r(h + 1)\}$ additional requests of size $h$. On the other hand, any matching contains at most $C_h$ requests of size at least $h$, of which at most $K_r(h+1)$ can be larger than $h$. The procedure thus attains the smaller of these two bounds, $C_h$ and $n_h(r) + K_r(h+1)$. By descending induction, we obtain

$$K_r(k+1) = 0, \quad K_r(h) = \min\{C_h,\ n_h(r) + K_r(h+1)\}. \tag{5}$$

Since $g_h > 0$ for every $h$, a matching that attains all the maxima in (5) also maximizes the sum in (4). It follows that the offline optimal profit is

$$b_{\mathrm{OPT}}(r) = \sum_{h=1}^{k} \pi_h\, a_h = \sum_{h=1}^{k} g_h\, K_r(h). \tag{6}$$

**Competitive criterion.** An oblivious adversary knows the algorithm and the distribution of its random choices. It chooses the complete input independently of their realization. Write $b_A(r, \omega)$ for the profit earned by algorithm $A$ under realization $\omega$. Its competitive ratio is

$$\mathrm{CR}(A) = \inf_{r:\, b_{\mathrm{OPT}}(r) > 0} \frac{\mathbb{E}_\omega[b_A(r, \omega)]}{b_{\mathrm{OPT}}(r)}. \tag{7}$$

Algorithm $A$ guarantees $z$ if $\mathrm{CR}(A) \geq z$. For a deterministic CT policy $A_\Theta$, write $b_\Theta(r)$ for its profit. For an RCT policy with probabilities $p_\Theta$, the expected profit is

$$b_{\boldsymbol{p}}(r) = \sum_{\Theta \in \mathcal{T}^{\mathrm{CT}}} p_\Theta\, b_\Theta(r). \tag{8}$$

Every term in (8) uses the same input. Allowing the adversary to select a different sequence for each matrix would reveal the initial draw. Denote the suprema over all deterministic and randomized online algorithms by $\mathrm{CR}_D^\star$ and $\mathrm{CR}_R^\star$, respectively.

## 2.4. Universal competitive bounds

The first-fit method can be used to derive a lower bound on the competitive ratio. An upper bound on the competitive ratio can be obtained by considering a sequence of blocks of requests in increasing order of size. Each block contains as many requests as there are initially compatible units. Since the horizon is unknown, a prescribed competitive guarantee must hold at the end of every block. The first block may correspond to any request size, since the arrival sequence need not contain requests of the smallest size.

**Theorem 1 (Universal bounds).** For the capacities and profits in Section 2.1, define

$$U = \min_{1 \leq t \leq k} \frac{C_t}{C_t + \sum_{i=t+1}^{k} C_i \left(1 - \frac{\pi_{i-1}}{\pi_i}\right)}. \tag{9}$$

Then the best attainable competitive ratios satisfy

$$\frac{\pi_1}{\pi_k} \leq C\mathrm{R}_{\mathrm{D}}^{\star} \leq C\mathrm{R}_{\mathrm{R}}^{\star} \leq U. \tag{10}$$

**Proof.** To establish the *lower bound*, we first show that the FF policy yields a matching of maximum cardinality for any arrival sequence $r$. The assertion is immediate if all resource units are occupied at the end of the sequence. Otherwise, let $h$ denote the largest index of a class with at least one unoccupied unit. Since this unit was available throughout the sequence, FF must have assigned every request of size at most $h$ to a class of index at most $h$. Moreover, all $C_{h+1}$ units in the higher classes are occupied. The cardinality of the resulting matching is therefore $\sum_{i=1}^{h} n_i(r) + C_{h+1}$. No matching can have a larger cardinality, since requests of size greater than $h$ can only be assigned to these $C_{h+1}$ units. Each request matched by FF earns at least $\pi_1$, whereas each request in an offline optimal matching earns at most $\pi_k$. Consequently, $\mathrm{CR}(\mathrm{FF}) \geq \pi_1/\pi_k$. The second inequality in (10) follows from the fact that a randomized algorithm may select a single deterministic algorithm with probability one.

To prove the *upper bound*, let $A$ be an arbitrary randomized online algorithm with competitive ratio $\rho$. For each $i$, let $P_i$ consist of $C_i$ requests of size $i$. Fix $t \in \{1, \ldots, k\}$ and consider the $k - t + 1$ sequences $P_t \cdots P_m$, where $t \leq m \leq k$. Since the length of the sequence is unknown to $A$, its decisions through block $P_i$ have the same distribution on all sequences containing this prefix. Let $y_i$ denote the expected number of requests accepted in $P_i$. The expected profit $F_m$ of $A$ and the offline optimal profit $G_m$ on $P_t \cdots P_m$ are given by

$$F_m = \sum_{i=t}^{m} \pi_i y_i, \qquad G_m = \sum_{i=t}^{m-1} c_i \pi_i + C_m \pi_m. \tag{11}$$

Indeed, an offline matching can fill each class $i = t, \ldots, m - 1$ with requests of its own size and all $C_m$ remaining compatible units with requests of size $m$. This assignment is optimal since each unit earns the largest profit possible on the given prefix.

By the definition of $\rho$, we have $F_i \geq \rho G_i$ for every $i = t, \ldots, k$. To use these inequalities, observe that $y_i = (F_i - F_{i-1})/\pi_i$, where $F_{t-1} = 0$. Summing over the blocks gives a positive coefficient for each prefix profit, since the profits increase strictly with size. Furthermore, all accepted requests must use one of the $C_t$ units compatible with size $t$. Hence,

$$\begin{aligned}
C_t \geq \sum_{i=t}^{k} y_i &= \frac{F_k}{\pi_k} + \sum_{i=t}^{k-1} \left( \frac{1}{\pi_i} - \frac{1}{\pi_{i+1}} \right) F_i \geq \rho \left[ \frac{G_k}{\pi_k} + \sum_{i=t}^{k-1} \left( \frac{1}{\pi_i} - \frac{1}{\pi_{i+1}} \right) G_i \right] \\
&= \rho \left[ C_t + \sum_{i=t+1}^{k} C_i \left( 1 - \frac{\pi_{i-1}}{\pi_i} \right) \right].
\end{aligned} \tag{12}$$

To obtain the last equality, set $G_{t-1} = 0$ and write the expression in brackets in the second line as $\sum_{i=t}^{k} (G_i - G_{i-1})/\pi_i$. By (11), $G_t = C_t \pi_t$ and $G_i - G_{i-1} = C_i(\pi_i - \pi_{i-1})$ for $i > t$. Dividing (12) by the coefficient of $\rho$ and taking the minimum over all starting sizes $t$ gives $\rho \leq U$. Since $A$ was arbitrary, this proves (10). ■

For the instance in Example 1, the three terms in (9) are $5/(5 + 2 + 1/2) = 2/3$, $4/(4 + 1/2) = 8/9$, and $1$. Thus, no online algorithm can guarantee more than two-thirds of the offline optimal profit in expectation. Sections 3 and 4 determine the best deterministic guarantee and show how randomization attains this upper bound.

# 3. Optimal deterministic threshold policies

This section focuses on determining optimal deterministic CT policy. The analysis begins by identifying worst-case sequences for a fixed threshold matrix. Their structure makes it possible to verify a proposed guarantee, and ultimately to determine whether any deterministic online algorithm can attain the upper bound in Theorem 1.

## 3.1. Characterization of worst-case arrival sequences

Evaluating the competitive ratio of a given deterministic CT policy requires determining the infimum of its profit ratio over all arrival sequences with positive offline optimal profit. Since the number of requests is unbounded, the set of such sequences is infinite. Moreover, even for a given collection of requests, different arrival orders may lead to different matching decisions and, consequently, different profit ratios. The following theorem establishes that the adversary need only determine which request sizes to include in the arrival sequence. Once these sizes are selected, both the number of requests of each size and their arrival order can be prescribed without loss of generality.

**Theorem 2 (Characterization of worst-case arrival sequences).** Let $\mathbf{c} = (c_1, \ldots, c_k)$ be an admissible capacity vector and let $\boldsymbol{\pi} = (\pi_1, \ldots, \pi_k)$ satisfy $0 < \pi_1 < \cdots < \pi_k$. For each $i = 1, \ldots, k$, let $P_i$ denote a block consisting of $C_i = \sum_{j=i}^{k} c_j$ requests of size $i$. For any nonempty subset $S = \{i_1, \ldots, i_m\} \subseteq \{1, \ldots, k\}$, where $i_1 < \cdots < i_m$, define the *saturated arrival sequence* $\mathbf{r}_S = P_{i_1} \cdots P_{i_m}$. Then, for every admissible deterministic cumulative-threshold matrix $\Theta \in \mathcal{T}^{\mathrm{CT}}$, the competitive ratio of the corresponding policy $A_\Theta$ is given by

$$\mathrm{CR}(A_\Theta) = \min_{\varnothing \neq S \subseteq \{1, \ldots, k\}} \frac{b_\Theta(\mathbf{r}_S)}{b_{\mathrm{OPT}}(\mathbf{r}_S)}. \tag{13}$$

**Proof.** Consider an arbitrary arrival sequence $\mathbf{r}$ with positive offline optimal profit. It suffices to construct a saturated arrival sequence $\mathbf{r}_S$ whose profit ratio is no greater than that of $\mathbf{r}$. If the CT policy accepts every request in $\mathbf{r}$, its profit ratio is one, and any nonempty subset $S$ satisfies this requirement. Suppose, therefore, that at least one request is rejected.

Let $u_j$ denote the final occupancy of class $j$ under the CT policy on $\mathbf{r}$. Construct $S$ by including every request size that would be rejected at these final occupancies. That is,

$$S = \{i \in \{1, \ldots, k\} : u_j \geq \theta_{i,j} \text{ for all } j \geq i\}. \tag{14}$$

Since class occupancies never decrease, each rejected request has a size in $S$. Consequently, $S$ is nonempty. It may also contain sizes that do not occur in $\mathbf{r}$.

Consider the resulting saturated sequence $\mathbf{r}_S$. Immediately before block $P_i$, the occupancy of each class $j \geq i$ cannot exceed $\theta_{i,j}$, since all preceding requests are smaller than $i$ and the thresholds are nondecreasing in request size. The $C_i$ requests in $P_i$ are sufficient to bring the occupancy of every compatible class $j$ to $\theta_{i,j}$, as the total number of additional assignments required is at most $C_i$. Let $v_j$ denote the final occupancy of class $j$ on $\mathbf{r}_S$. If

$$\alpha_j = \max\big(\{0\} \cup (S \cap \{1, \ldots, j\})\big),$$

then $v_j = \theta_{\alpha_j,j}$, since $P_{\alpha_j}$ is the last block that can use class $j$ whenever $\alpha_j > 0$. If $\alpha_j = 0$, class $j$ remains empty. By (14) and the convention $\theta_{0,j} = 0$, it follows that $v_j \leq u_j$ for every $j$.

Although no class has a higher final occupancy on $\mathbf{r}_S$, comparing the profits earned on the two sequences also requires accounting for the sizes of the matched requests. For any arrival sequence $\boldsymbol{\sigma}$, let $J_{\boldsymbol{\sigma}}(h)$ denote the number of requests of size at least $h$ matched by the CT policy. Recall that $K_{\boldsymbol{\sigma}}(h)$ denotes the maximum such number over all feasible matchings.

First, consider any $h \in S$. A request of size $i < h$ assigned to a class of index at least $h$ on $\mathbf{r}$ must itself have a size belonging to $S$. To see this, observe that all classes $i, \ldots, h-1$ were ineligible for size $i$ when the request was assigned and remained ineligible thereafter. Furthermore, since $h \in S$, threshold monotonicity implies that

$$u_j \geq \theta_{h,j} \geq \theta_{i,j}, \qquad j = h, \ldots, k.$$

Thus, every class compatible with size $i$ is ineligible for that size at the final occupancies, establishing that $i \in S$.

Let $\ell$ be the largest element of $S$ smaller than $h$, or zero if no such element exists. By the preceding argument, every request smaller than $h$ assigned to a class $j \geq h$ on $\mathbf{r}$ has size at most $\ell$. At most $\theta_{\ell,j}$ such requests can be assigned to class $j$, since each requires the occupancy of that class to be strictly below its corresponding threshold, which is at most $\theta_{\ell,j}$. On $\mathbf{r}_S$, exactly $\theta_{\ell,j}$ units of class $j$ are occupied immediately before $P_h$. All subsequent assignments involve requests of size at least $h$. Consequently,

$$J_{\mathbf{r}}(h) \geq \sum_{j=h}^{k} \left(u_j - \theta_{\ell,j}\right) \geq \sum_{j=h}^{k} \left(v_j - \theta_{\ell,j}\right) = J_{\mathbf{r}_S}(h). \tag{15}$$

Moreover, block $P_h$ alone contains enough requests to occupy all $C_h$ compatible resource units in an offline matching. Hence,

$$K_{\mathbf{r}}(h) \leq C_h = K_{\mathbf{r}_S}(h).$$

Together with (15), this establishes that, for every $h \in S$,

$$J_{\mathbf{r}}(h) \geq J_{\mathbf{r}_S}(h), \qquad K_{\mathbf{r}}(h) - J_{\mathbf{r}}(h) \leq K_{\mathbf{r}_S}(h) - J_{\mathbf{r}_S}(h). \tag{16}$$

It remains to establish (16) for sizes outside $S$. This follows by descending induction on $h$, with $J_{\boldsymbol{\sigma}}(k+1) = K_{\boldsymbol{\sigma}}(k+1) = 0$. Suppose that (16) holds at $h+1$ and that $h \notin S$. Every request of size $h$ is accepted on $\mathbf{r}$, whereas no such request occurs in $\mathbf{r}_S$. Therefore,

$$J_{\mathbf{r}}(h) = n_h(\mathbf{r}) + J_{\mathbf{r}}(h+1), \qquad J_{\mathbf{r}_S}(h) = J_{\mathbf{r}_S}(h+1).$$

The first inequality in (16) follows immediately. From (5),

$$K_{\mathbf{r}}(h) \leq n_h(\mathbf{r}) + K_{\mathbf{r}}(h+1),$$

whereas $K_{\mathbf{r}_S}(h) = K_{\mathbf{r}_S}(h+1)$. Consequently,

$$K_{\mathbf{r}}(h) - J_{\mathbf{r}}(h) \leq K_{\mathbf{r}}(h+1) - J_{\mathbf{r}}(h+1) \leq K_{\mathbf{r}_S}(h+1) - J_{\mathbf{r}_S}(h+1) = K_{\mathbf{r}_S}(h) - J_{\mathbf{r}_S}(h).$$

Thus, (16) holds for every $h = 1, \ldots, k$.

Finally, multiplying the two inequalities in (16) by the positive profit increments $g_h = \pi_h - \pi_{h-1}$ and summing over $h$ gives, by (4)–(6),

$$b_{\Theta}(\mathbf{r}) \geq b_{\Theta}(\mathbf{r}_S)$$

and

$$b_{\mathrm{OPT}}(\mathbf{r}) - b_{\Theta}(\mathbf{r}) \leq b_{\mathrm{OPT}}(\mathbf{r}_S) - b_{\Theta}(\mathbf{r}_S).$$

Hence, replacing $\mathbf{r}$ by $\mathbf{r}_S$ weakly decreases the online profit while weakly increasing the difference between the offline and online profits. Since $x/(x+y)$ is nondecreasing in $x$ and nonincreasing in $y$ for nonnegative $x$ and $y$ with $x + y > 0$,

$$\frac{b_{\Theta}(\mathbf{r}_S)}{b_{\mathrm{OPT}}(\mathbf{r}_S)} \leq \frac{b_{\Theta}(\mathbf{r})}{b_{\mathrm{OPT}}(\mathbf{r})}.$$

Since every saturated arrival sequence is itself an admissible arrival sequence, (13) follows. ■

**Example 1 (continued).** Consider the threshold matrix introduced in Section 2.2 and suppose that one medium parcel, three small parcels, and one large parcel arrive in this order. The CT policy accepts the medium parcel, the first two small parcels, and the large parcel, earning a profit of 800. The offline optimal matching accommodates all five parcels and earns a profit of 900. The final occupancy vector is $(1,2,1)$. At these occupancies, an additional small or large parcel would be rejected, whereas a medium parcel could still be accepted. Thus, $S = \{1,3\}$, and the corresponding saturated arrival sequence is $P_1 P_3$, consisting of five small parcels followed by one large parcel. On this sequence, the CT policy earns 700, whereas the offline optimal profit is 800. The transformation therefore reduces the profit ratio from $8/9$ to $7/8$, illustrating the construction in the proof of Theorem 2.

Theorem 2 reduces the evaluation of a given deterministic CT policy to the consideration of $2^k - 1$ saturated arrival sequences, irrespective of the magnitudes of the resource capacities. However, the number of these sequences grows exponentially with the number of resource classes. The following subsection exploits their block structure to verify a prescribed competitive guarantee without explicitly enumerating them.

## 3.2. Shortest-path verification

Consider two consecutive blocks $P_h$ and $P_i$, with $h < i$, in a saturated arrival sequence. Upon completion of $P_h$, the occupancy of every class $j \geq i$ is $\theta_{h,j}$, irrespective of the blocks preceding $P_h$. Consequently, the additional profit earned by the CT policy during $P_i$ depends only on $h$ and $i$. A similar property holds for the offline optimal profit. These observations allow the contribution of each block to be represented by an arc in a directed acyclic graph.

**Proposition 1 (Shortest-path and quadratic-time verification).** Let $\boldsymbol{c} = (c_1, \ldots, c_k)$ be an admissible capacity vector, let $\boldsymbol{\pi} = (\pi_1, \ldots, \pi_k)$ satisfy $0 < \pi_1 < \cdots < \pi_k$, and let $\Theta \in \mathcal{T}^{\mathrm{CT}}$ be an admissible deterministic cumulative−threshold matrix. For a prescribed competitive ratio $z \in [0,1]$, consider the directed acyclic graph $G = (V, E)$, where $V = \{0,1, \ldots, k\}$ and $E = \{(h, i): 0 \leq h < i \leq k\}$. For each arc $(h, i) \in E$, define its length as

$$w_{h,i}(\Theta, z) = \pi_i \sum_{j=i}^{k} (\theta_{i,j} - \theta_{h,j}) - z(\pi_i - \pi_h) C_i. \tag{17}$$

where $C_i = \sum_{j=i}^{k} c_j$, $\pi_0 = 0$, and $\theta_{0,j} = 0$ for $j = 1, \ldots, k$. Let $D_i$ denote the length of a shortest path from vertex $0$ to vertex $i$ in $G$. Then, the following statements hold.

(i) The deterministic CT policy associated with $\Theta$ attains a competitive ratio of at least $z$ if and only if $D_i \geq 0$ for every $i = 1, \ldots, k$.

(ii) Determining whether $\mathrm{CR}(A_\Theta) \geq z$ and, if this inequality fails, constructing a saturated arrival sequence on which the profit ratio is strictly smaller than $z$ can be accomplished in $O(k^2)$ arithmetic operations.

**Proof.** Each path $0 = i_0 < i_1 < \cdots < i_m$ with $m \geq 1$ corresponds to the saturated sequence $\mathbf{r}_S = P_{i_1} \cdots P_{i_m}$, where $S = \{i_1, \ldots, i_m\}$. Conversely, every saturated arrival sequence determines a unique such path. As established in the proof of Theorem 2, immediately before block $P_{i_\ell}$, the occupancy of each class $j \geq i_\ell$ is $\theta_{i_{\ell-1},j}$. Upon completion of the block, its occupancy is $\theta_{i_\ell,j}$. Since each additional assignment earns a profit of $\pi_{i_\ell}$, the total profit of the CT policy is

$$b_\Theta(\mathbf{r}_S) = \sum_{\ell=1}^{m} \pi_{i_\ell} \sum_{j=i_\ell}^{k} \left(\theta_{i_\ell,j} - \theta_{i_{\ell-1},j}\right). \tag{18}$$

For the offline optimum, process the requests in decreasing order of size as in Section 2.3. In the prefix ending with $P_{i_\ell}$, this block fills all $C_{i_\ell}$ compatible units. For $\ell > 1$, block $P_{i_{\ell-1}}$ then fills every unit in classes $i_{\ell-1}, \ldots, i_\ell - 1$. Without $P_{i_\ell}$, the preceding block would also have filled classes $i_\ell, \ldots, k$. In either case, the same units remain available to all earlier blocks. Thus, adding $P_{i_\ell}$ increases the offline optimal profit by $\left(\pi_{i_\ell} - \pi_{i_{\ell-1}}\right) C_{i_\ell}$. With $\pi_0 = 0$, this expression also applies to the first block, giving

$$b_{\mathrm{OPT}}(\mathbf{r}_S) = \sum_{\ell=1}^{m} \left(\pi_{i_\ell} - \pi_{i_{\ell-1}}\right) C_{i_\ell}. \tag{19}$$

Combining (17)–(19) gives

$$\sum_{\ell=1}^{m} w_{i_{\ell-1},i_\ell}(\Theta, z) = b_\Theta(\mathbf{r}_S) - z b_{\mathrm{OPT}}(\mathbf{r}_S).$$

Since $b_{\mathrm{OPT}}(\mathbf{r}_S) > 0$, the path has negative length if and only if the profit ratio on $\mathbf{r}_S$ is strictly smaller than $z$. By Theorem 2, the prescribed guarantee holds if and only if every path originating at vertex 0 has nonnegative length. This is equivalent to $D_i \geq 0$ for every $i = 1, \ldots, k$, proving (i).

Since every arc leads to a vertex of larger index, the shortest-path distances can be computed recursively in increasing order of the vertex indices.

$$D_0 = 0, \qquad D_i = \min_{0 \leq h < i} \{D_h + w_{h,i}(\Theta, z)\}, \qquad i = 1, \ldots, k. \tag{20}$$

For each row $h = 1, \ldots, k$ of the threshold matrix, all suffix sums $\sum_{j=i}^{k} \theta_{h,j}$ with $i \geq h$ can be computed in a single pass from right to left. Computing these sums for all rows requires $O(k^2)$ arithmetic operations and allows each arc length to be evaluated in constant time. Since (20) examines each of the $k(k+1)/2$ arcs exactly once, all shortest-path distances can be computed in $O(k^2)$ arithmetic operations.

If $D_i < 0$ for some vertex $i$, a shortest path from vertex 0 to $i$ can be recovered by recording a minimizing predecessor in (20) and tracing the predecessors backward. The nonzero vertices of this path determine a subset $S$ whose corresponding saturated sequence violates the prescribed guarantee. Recovering this subset requires at most $k$ additional steps, establishing (ii). ■

Procedure 2 summarizes the verification method established in Proposition 1. If the prescribed guarantee fails, the procedure identifies a saturated arrival sequence on which the profit ratio falls below the target.

**Procedure 2. Verification of a prescribed competitive guarantee**

**Input.** Capacity vector $\mathbf{c}$, profit vector $\boldsymbol{\pi}$, admissible deterministic CT matrix $\Theta$, and target competitive ratio $z \in [0,1]$.
**Output.** A feasibility indicator and, if the guarantee does not hold, a violating subset $S \subseteq \{1, \ldots, k\}$.

Set $D_0 = \pi_0 = C_{k+1} = 0$ and $H_{0,i} = 0$ for $i = 1, \ldots, k$.<br>
**For** $i = k, k-1, \ldots, 1$ **do**<br>
  Set $C_i = c_i + C_{i+1}$.<br>
**For** $h = 1, \ldots, k$ **do**<br>
  Set $H_{h,k+1} = 0$.<br>
  **For** $i = k, k-1, \ldots, h$ **do**<br>
    Set $H_{h,i} = \theta_{h,i} + H_{h,i+1}$.<br>
**For** $i = 1, \ldots, k$ **do**<br>
  Set $D_i = +\infty$.<br>
  **For** $h = 0, \ldots, i-1$ **do**<br>
    Compute $w_{h,i}(\Theta, z) = \pi_i \left( H_{i,i} - H_{h,i} \right) - z(\pi_i - \pi_h) C_i$.<br>
    **If** $D_h + w_{h,i}(\Theta, z) < D_i$ **then**<br>
      Set $D_i = D_h + w_{h,i}(\Theta, z)$ and $p_i = h$.<br>
    **If** $D_i \geq 0$ for every $i = 1, \ldots, k$, **return feasible**.<br>
Set $v = \min\{i \in \{1, \ldots, k\} : D_i < 0\}$ and $S = \varnothing$.<br>
**While** $v > 0$ **do**<br>
  Add $v$ to $S$ and set $v = p_v$.<br>
**Return infeasible** and $S$.

**Example 1 (continued).** Figure 3 illustrates the verification procedure for the threshold matrix introduced in Section 2.2 with $z = 0.60$. Consider the path $(0,1,2,3)$, corresponding to the saturated arrival sequence $P_1 P_2 P_3$. The first two arcs have lengths $300 - 0.60(500) = 0$ and $400 - 0.60(400) = 160$, respectively. Since all resource units are occupied upon completion of $P_2$, the final block generates no additional online profit but increases the offline optimal profit by 200. Consequently, the last arc has length $0 - 0.60(200) = -120$. Despite this negative arc length, the total path length is 40. The shortest-path distances are $D_1 = 0$, $D_2 = 160$, and $D_3 = 40$. By Proposition 1, the prescribed competitive guarantee is attained. Furthermore, the path $(0,1)$ has zero length, indicating that the profit ratio on $P_1$ is exactly $0.60$. Thus, the competitive ratio of this CT policy is $0.60$.

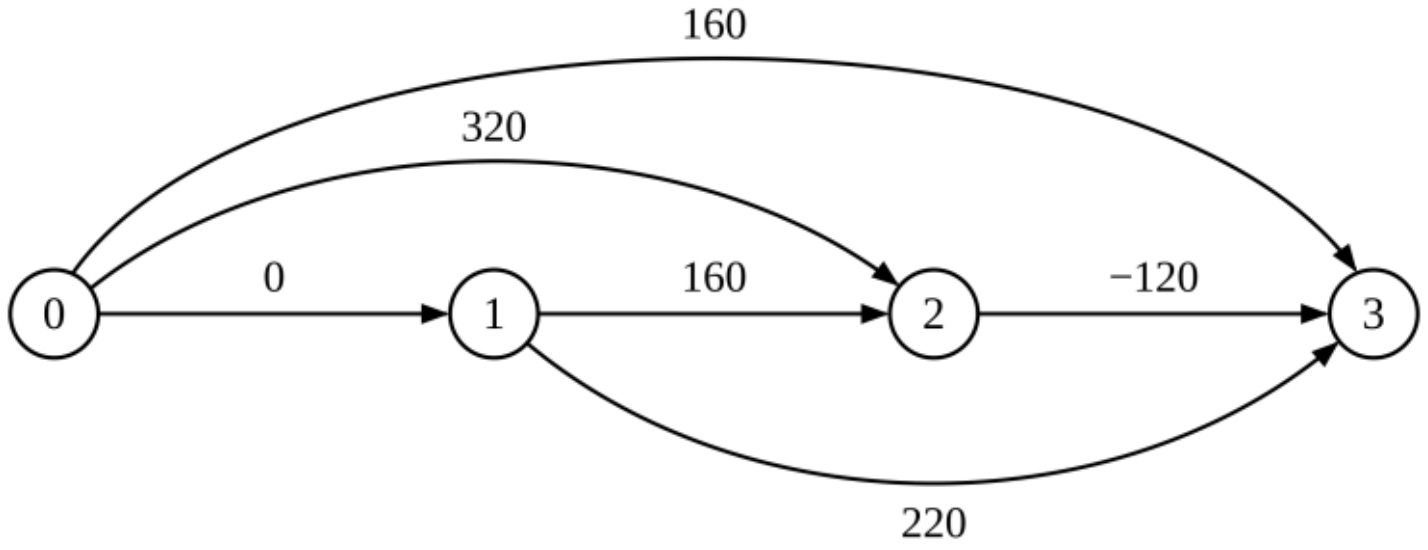

**Figure 3.** Shortest-path verification for the CT policy in Example 1 at $z = 0.60$.

## 3.3. Optimal deterministic cumulative-threshold policies

The threshold matrix in (3) guarantees 60% of the offline optimal profit in Example 1. Let us see whether a different choice of thresholds can improve this guarantee, or More generally, a CT policy can attain the best competitive ratio achievable by any deterministic online algorithm.

By Proposition 1, a CT policy guarantees $z$ if and only if every shortest-path distance in (20) is nonnegative. Increasing the thresholds for size $i$ can improve performance on sequences ending with $P_i$ but leave fewer units available for subsequent blocks. The construction therefore considers request sizes in increasing order and grants each size the minimum access to higher classes needed to keep $D_i$ nonnegative.

Let us number the resource units in increasing order of their classes. With $L_i = N - C_i$ for $i = 1, \ldots, k + 1$, class $j$ occupies positions $L_j + 1, \ldots, L_{j+1}$. Let $B_i$ be the last position accessible to a request of size $i$. The number of accessible positions in class $j \geq i$ is

$$\theta_{i,j} = \min\{c_j, \max\{0, B_i - L_j\}\}, \qquad 1 \leq i \leq j \leq k. \tag{21}$$

For integers $B_1 \leq \cdots \leq B_k = N$ with $B_i \geq L_{i+1}$, the thresholds in each column are nondecreasing and $\theta_{i,i} = c_i$. Thus, (21) satisfies (2). Since units within a class are interchangeable, they can be assigned in order of position. The CT policy then selects the first free position in $(L_i, B_i]$ and rejects the request if none is available.

Suppose that $P_i$ immediately follows $P_h$ in a saturated sequence. At the end of $P_h$, every position in $(L_h, B_h]$ is occupied and none above $B_h$ has been used. Hence, $P_i$ fills exactly $B_i - \max\{B_h, L_i\}$ positions. Taking $B_0 = \pi_0 = 0$ also covers the first block. The arc lengths in (17) become

$$w_{h,i}(\Theta, z) = \pi_i(B_i - \max\{B_h, L_i\}) - z(\pi_i - \pi_h)C_i. \tag{22}$$

For fixed $B_1, \ldots, B_{i-1}$, let $\widehat{D}_i$ be the shortest-path distance to vertex $i$ when all compatible units are accessible to size $i$, that is, when $B_i = N$. By (20) and (22),

$$\widehat{D}_i = \min_{0 \leq h < i}\{D_h + \pi_i(N - \max\{B_h, L_i\}) - z(\pi_i - \pi_h)C_i\}. \tag{23}$$

Each unit reduction in $B_i$ decreases the length of every incoming arc by $\pi_i$ and leaves all earlier distances unchanged. If $\widehat{D}_i \geq 0$, at most $\lfloor \widehat{D}_i / \pi_i \rfloor$ positions can therefore be withheld from size $i$. The smallest admissible value of $B_i$ and the resulting distance are

$$B_i = \max\{B_{i-1}, L_{i+1}, N - \lfloor \widehat{D}_i / \pi_i \rfloor\}, \qquad D_i = \widehat{D}_i - \pi_i(N - B_i). \tag{24}$$

If $\widehat{D}_i < 0$, no choice of $B_i$ can meet the target given the preceding thresholds. Procedure 3 then recovers a shortest path to $i$. Since all incoming arc lengths change by the same amount in (24), the predecessor selected in (23) remains a minimizing predecessor.

**Procedure 3. Construction of deterministic cumulative thresholds**

**Input.** Capacity vector $\mathbf{c}$, profit vector $\boldsymbol{\pi}$, and target competitive ratio $0 \le z \le 1$.
**Output.** A threshold matrix attaining z, or block indices certifying its unattainability.

1. Compute $C_i$ and $L_i$ for $i = 1, \ldots, k+1$. Set $B_0 = D_0 = \pi_0 = 0$.
2. Set $B_i = N$ for $i = 1, \ldots, k$.
3. **For** $i = 1, \ldots, k$ **do**
4.   Compute $\widehat{D}_i$ from (23) and record the smallest minimizing predecessor $p_i$.
5.   **If** $\widehat{D}_i < 0$ **then**
6.     Set $D_i = \widehat{D}_i$ and retain $B_i = N$.
7.     Trace the predecessors from $i$ back to 0.
8.     **Return** the nonzero vertices of this path in increasing order.
9.   Compute $B_i$ and $D_i$ from (24).
10. **Return** the threshold matrix $\Theta$ defined by (21).

By Proposition 1, the distance to each vertex on the recovered path equals the profit earned by the CT policy on the corresponding prefix less $z$ times the offline optimal profit. The following lemma shows that, at each intermediate vertex, this surplus is smaller than the profit from one match in the current block.

**Lemma 1 (Properties of a violating shortest path).** Suppose that Procedure 3 stops at the first vertex $v$ with $\widehat{D}_v < 0$. Let $0 = i_0 < i_1 < \cdots < i_m = v$ be the path obtained by tracing the recorded predecessors. For every $s = 1, \ldots, m-1$,

$$B_{i_s} > L_{i_{s+1}}, \qquad 0 \le D_{i_s} < \pi_{i_s}.$$

**Proof.** Consider any positive predecessor $h = p_i$ on the path. If $B_h \le L_i$, the difference between the terms for $h$ and 0 in (23) is $D_h + z\pi_h C_i \ge 0$. Since ties favor the smallest index, $h$ could not have been selected. Hence $B_h > L_i$.

Let $a$ be the smallest positive index with $B_a = B_h$. Then $B_a > B_{a-1}$ and $B_a = B_h > L_i \ge L_{a+1}$. Thus, the third term in (24) determines $B_a$, giving $0 \le D_a < \pi_a$. Since $h$ minimizes (23) and $B_a = B_h$, comparison with the term for $a$ gives

$$D_h + z\pi_h C_i \le D_a + z\pi_a C_i.$$

As $a \le h$, it follows that $0 \le D_h \le D_a < \pi_a \le \pi_h$. Every intermediate vertex is a positive predecessor on the path, which proves the result. ■

**Theorem 3 (Optimality of deterministic CT policies).** Let $\mathbf{c} = (c_1, \ldots, c_k)$ be an admissible capacity vector and let $\boldsymbol{\pi} = (\pi_1, \ldots, \pi_k)$ satisfy $0 < \pi_1 < \cdots < \pi_k$. Then the following statements hold.

(i) There exists a CT policy of the form (21) that is optimal among all deterministic online algorithms. In particular, the optimal competitive ratio $z_{\mathrm{CT}}^{\star}$ among deterministic CT policies satisfies

$$z_{\mathrm{CT}}^{\star} = \max_{\Theta \in \mathcal{T}^{\mathrm{CT}}} \mathrm{CR}(A_{\Theta}) = \mathrm{CR}_D^{\star}. \tag{25}$$

(ii) For any $0 \leq z \leq 1$, Procedure 3 determines whether $\mathrm{CR}_D^{\star} \geq z$ and, if so, constructs a matrix $\Theta \in \mathcal{T}^{\mathrm{CT}}$ satisfying $\mathrm{CR}(A_{\Theta}) \geq z$ in $O(k^2)$ time.

(iii) If $\mathrm{CR}_D^{\star} < z$, Procedure 3 returns indices $i_1 < \cdots < i_m$ in $O(k^2)$ time such that every deterministic online algorithm earns less than $z$ times the offline optimal profit on at least one prefix $P_{i_1} \cdots P_{i_s}$, $1 \leq s \leq m$. Here $P_i$ consists of $\sum_{j=i}^{k} c_j$ requests of size $i$.

**Proof.** Fix $0 \leq z \leq 1$. If Procedure 3 returns a matrix, (24) ensures that it satisfies (2) and that every shortest-path distance is nonnegative. Proposition 1 therefore gives $\mathrm{CR}(A_{\Theta}) \geq z$.

Otherwise, consider the path in Lemma 1 and the matrix (21) at termination. Write $r_s = P_{i_1} \cdots P_{i_s}$ for the prefix ending with block $P_{i_s}$. Each prefix of the path is itself a shortest path. By Proposition 1, its length is

$$D_{i_s} = b_{\Theta}(r_s) - z b_{\mathrm{OPT}}(r_s), \qquad 1 \leq s \leq m. \tag{26}$$

Let $M_s$ be the number of requests matched by $A_{\Theta}$ on $r_s$. The first block fills $(L_{i_1}, B_{i_1}]$. By Lemma 1, $B_{i_{s-1}} > L_{i_s}$ for $s > 1$, so each subsequent block fills $(B_{i_{s-1}}, B_{i_s}]$. Since $B_v = N$, the policy exhausts all units compatible with size $i_1$. Thus,

$$M_s = B_{i_s} - L_{i_1}, \qquad M_m = N - L_{i_1} = C_{i_1}. \tag{27}$$

Consider any deterministic online algorithm $A$ that meets the target on every proper block prefix. Write $X_s$ and $b_A(r_s)$ for its match count and profit on $r_s$. Since the horizon is unknown, the decisions of $A$ on each prefix are unchanged if the sequence ends there. With $X_0 = M_0 = 0$, the two algorithms make $X_{\ell} - X_{\ell-1}$ and $M_{\ell} - M_{\ell-1}$ matches in block $P_{i_{\ell}}$, respectively. Each such match earns $\pi_{i_{\ell}}$. Summation by parts gives

$$b_A(r_s) - b_{\Theta}(r_s) = \pi_{i_s}(X_s - M_s) - \sum_{\ell=1}^{s-1} \left(\pi_{i_{\ell+1}} - \pi_{i_{\ell}}\right)(X_{\ell} - M_{\ell}). \tag{28}$$

Suppose that $s < m$ is the first index with $X_s < M_s$. Integrality gives $X_s - M_s \leq -1$, whereas $X_{\ell} - M_{\ell} \geq 0$ for $\ell < s$. Since profits increase with size, (28) implies that $A$ earns at least $\pi_{i_s}$ less than the CT policy on $r_s$. By (26) and Lemma 1,

$$b_A(r_s) \leq b_{\Theta}(r_s) - \pi_{i_s} = z b_{\mathrm{OPT}}(r_s) + D_{i_s} - \pi_{i_s} < z b_{\mathrm{OPT}}(r_s),$$

contrary to the assumed guarantee. Hence $X_s \geq M_s$ for every $s < m$.

Every accepted request in $r_m$ must use one of the $C_{i_1}$ units compatible with size $i_1$. Thus $X_m \leq C_{i_1} = M_m$ by (27). Applying (28) at $s = m$ and using $D_v < 0$ gives

$$b_A(r_m) \leq b_\Theta(r_m) = z b_{\mathrm{OPT}}(r_m) + D_v < z b_{\mathrm{OPT}}(r_m).$$

Every deterministic algorithm therefore fails on at least one block prefix, although the failing prefix may depend on the algorithm.

It follows that every guarantee attainable by a deterministic online algorithm is attained by a policy of the form (21). Since $\mathcal{T}^{\mathrm{CT}}$ is finite and nonempty, its maximum competitive ratio exists and equals the supremum over all deterministic online algorithms. This proves (25).

Finally, (23) examines at most $k(k+1)/2$ predecessor pairs, each in constant time. Forming the matrix in (21) takes $O(k^2)$ operations, and tracing the recorded predecessors takes at most $k$ steps. This establishes (ii) and (iii). ■

**Example 1 (continued).** At $z = 0.60$, accepting all five small parcels yields 500 against a target of 300. Each position withheld from small parcels reduces the profit by 100, so two positions can be withheld. Procedure 3 gives $(B_1, B_2, B_3) = (3,5,5)$ and $(D_1, D_2, D_3) = (0,160,40)$, recovering the matrix in (3) and the distances in Figure 3.

At $z = 0.61$, the first block requires a profit of at least 305, forcing the acceptance of at least four small parcels. The distances are now $(95,51,-71)$, and the procedure returns $(1,2,3)$. The constructed policy earns 600 on $P_1P_2P_3$, falling short of the target of 671 by 71.

The same sequence rules out every guarantee above $3/5$. To exceed $3/5$ on $P_1$, a deterministic algorithm must accept at least four small parcels. If it then accepts a medium parcel, it earns at most 600 on $P_1P_2P_3$, compared with an offline optimum of 1,100. If it rejects all medium parcels, it earns at most 500 on $P_1P_2$, compared with an offline optimum of 900. Thus, the optimal deterministic competitive ratio is exactly $3/5$.

## 3.4. A compact MILP model

Procedure 3 determines whether a prescribed competitive ratio is attainable by a deterministic online algorithm and, whenever possible, constructs a threshold matrix attaining it. An alternative approach is to determine the optimal competitive ratio and the corresponding threshold matrix simultaneously. The shortest-path characterization established in Proposition 1 provides the basis for a compact mixed-integer linear programming (MILP) formulation of this optimization problem.

Recall that a deterministic CT policy guarantees a competitive ratio of at least $z$ if and only if every path originating at vertex 0 in the graph of Proposition 1 has nonnegative length. Although the number of such paths grows exponentially with the number of resource classes, this requirement can be expressed through a polynomial number of linear inequalities. To this end, let $\rho_i$ denote a lower bound on the length of every path from vertex 0 to vertex $i$. With $E$ denoting the arc set of Proposition 1, the resulting formulation is

$$\max_{\Theta,z,\boldsymbol{\rho}} z \tag{29}$$

subject to:

$$\rho_0 = 0, \tag{30}$$

$$\rho_i \geq 0 \ , \qquad 1 \leq i \leq k \tag{31}$$

$$\rho_i \leq \rho_h + w_{h,i}(\Theta, z) \qquad (h, i) \in E \tag{32}$$

$$\Theta \in \mathcal{T}^{\mathrm{CT}}, \tag{33}$$

$$0 \leq z \leq 1. \tag{34}$$

Since each arc length $w_{h,i}(\Theta, z)$ is linear in the threshold variables and $z$, formulation (29)–(34) is a MILP with $O(k^2)$ variables and $O(k^2)$ constraints.

To establish the validity of the formulation, consider any path from vertex 0 to vertex $i$. Summing (32) along this path and using (30) shows that its length is at least $\rho_i$, which is nonnegative by (31). Conversely, if every path originating at vertex 0 has nonnegative length, setting $\rho_i = D_i$ for every vertex satisfies (30)–(32) by (20). It follows from Proposition 1 that, for a given pair $(\Theta, z)$, there exists a vector $\boldsymbol{\rho}$ satisfying (30)–(34) if and only if $\Theta \in \mathcal{T}^{\mathrm{CT}}$ and $0 \leq z \leq \mathrm{CR}(A_{\boldsymbol{\Theta}})$. By Theorem 3, the optimal objective value of (29)–(34) is therefore $\mathrm{CR}_D^{\star}$.

Appendix A presents alternative mathematical programming formulations and Benders decomposition methods for evaluating and optimizing deterministic CT policies, including an extension to arbitrary positive request profits. Under strictly increasing profits, the equivalence of these formulations to the compact formulation is established.

# 4. Optimal randomized threshold policies

Theorem 3 establishes that deterministic CT policies attain the optimal competitive ratio among all deterministic online algorithms. Nevertheless, this ratio may fall strictly below the universal upper bound established in Theorem 1. In Example 1, the optimal deterministic competitive ratio is $3/5$, whereas the upper bound is $2/3$. It is the time to ask whether this gap can be eliminated by randomizing over predetermined threshold matrices before the first arrival, or can additional randomization during the arrival sequence improve the competitive guarantee.

This section establishes that a single random draw before the first arrival suffices to attain the universal upper bound against an oblivious adversary. An optimal randomized CT policy is constructed, and a tight upper bound on the number of threshold matrices required to attain the optimal competitive ratio is derived. Finally, the improvement attributable to randomization is shown to equal the additive integrality gap of the MILP formulation developed in Section 3.4.

## 4.1. Construction of a randomized CT policy

From a game-theoretic perspective, competitive analysis can be formulated as a two-player zero-sum game between the designer of an online algorithm and an adversary (Karp, 1992). In the present setting, the pure strategies of the designer correspond to the admissible threshold matrices in $\mathcal{T}^{\mathrm{CT}}$, whereas those of the adversary correspond to the possible arrival sequences. The designer specifies a probability distribution over the admissible threshold matrices. Having observed this distribution, the oblivious adversary selects an arrival sequence that minimizes the ratio of the expected online profit to the offline optimal profit, without observing the realization of the threshold matrix.

The adversary need only consider a finite set of arrival sequences. Indeed, once $C_i$ requests of size $i$ have arrived, either all compatible units are occupied or at least one such request has been rejected. In either case, no subsequent request of size $i$ can be accepted by the same CT policy. Moreover, an offline optimal matching can use at most $C_i$ requests of this size. Removing any further occurrences therefore preserves both profits for every matrix. Let $\mathcal{R}$ denote the set of nonempty sequences satisfying $n_i(r) \leq C_i$ for all $i$. With $\Delta(X)$ denoting the set of probability distributions on a finite set $X$, the optimal competitive ratio of RCT policies is

$$z^{\star}_{\mathrm{RCT}} = \max\nolimits_{\boldsymbol{p} \in \Delta(\mathcal{T}^{\mathrm{CT}})} \min\nolimits_{r \in \mathcal{R}} \frac{\sum_{\Theta \in \mathcal{T}^{\mathrm{CT}}} p_{\Theta} \, b_{\Theta}(r)}{b_{\mathrm{OPT}}(r)}. \tag{35}$$

Although Theorem 2 characterizes the worst-case arrival sequences for any given deterministic CT policy, its direct application to (35) is complicated by the dependence of the constructed saturated sequence on the threshold matrix. In particular, different realizations of the randomized policy may give rise to different worst-case arrival sequences. An oblivious adversary, however, must select a common arrival sequence for all possible realizations. Consequently, Theorem 2 alone does not justify restricting the minimization in (35) to saturated arrival sequences.

The construction of an optimal RCT policy is motivated by the incremental offline optimal profit associated with successive saturated blocks. As established in (19), the arrival of a saturated block of size $i + 1$ immediately following a saturated block of size $i$ increases the offline optimal profit by $C_{i+1}(\pi_{i+1} - \pi_i)$. To attain a fraction $U$ of this increment, the corresponding fractional number of additional assignments of size $i + 1$ is $UC_{i+1}(1 - \pi_i/\pi_{i+1})$. Accordingly, the fractional position cutoffs are defined as

$$W_i = N - U \sum_{h=i+1}^{k} C_h \left(1 - \frac{\pi_{h-1}}{\pi_h}\right), \qquad 1 \leq i \leq k. \tag{36}$$

Since the fractional position cutoffs need not be integers, a common random shift $\xi$, uniformly distributed over $[0,1)$, is introduced to obtain integer position cutoffs while preserving their ordering and expected values. The resulting integer position cutoffs and cumulative thresholds are given by

$$B_i(\xi) = \lfloor W_i + \xi \rfloor, \quad \theta_{i,j}(\xi) = \min\{c_j, \max\{0, B_i(\xi) - L_j\}\}, \quad 1 \le i < j \le k. \tag{37}$$

The common shift in (37) is related to systematic sampling (Madow, 1949). Each noninteger cutoff $W_i$ introduces a breakpoint at $\xi = 1 - (W_i - \lfloor W_i \rfloor)$. Since $W_k = N$, there are at most $k - 1$ distinct interior breakpoints. These partition $[0,1)$ into at most $k$ subintervals on each of which the threshold matrix is constant. The probability of each matrix is the total length of the subintervals on which it is selected. Procedure 4 constructs the matrices and their probabilities.

**Procedure 4. Construction of an optimal randomized CT policy**

**Input:** Capacity vector $\boldsymbol{c}$ and profit vector $\boldsymbol{\pi}$.

**Output:** An optimal probability distribution $\boldsymbol{p}^* = (p_1^*, \ldots, p_d^*)$ and the corresponding threshold matrices $\Theta^1, \ldots, \Theta^d$.

1: Compute $C_i$ and $N$ using (1). Set $L_i = N - C_i$ for $i = 1, \ldots, k$.<br>
2: Compute $U$ using (9) and $W_i$ using (36) for $i = 1, \ldots, k$.<br>
3: Set $S = \{0,1\}$.<br>
4: **for** $i = 1, \ldots, k - 1$ **do**<br>
5: $\quad$ **if** $W_i \notin \mathbb{Z}$ **then**<br>
6: $\qquad$ $S \leftarrow S \cup \{1 - W_i + \lfloor W_i \rfloor\}$.<br>
7: $\quad$ **end if**<br>
8: **end for**<br>
9: Sort the elements of $S$ in increasing order as $0 = \tau_0 < \tau_1 < \cdots < \tau_d = 1$.<br>
10: **for** $\ell = 1, \ldots, d$ **do**<br>
11: $\quad$ $p_\ell^* \leftarrow \tau_\ell - \tau_{\ell-1}$.<br>
12: $\quad$ $B_i^\ell \leftarrow \lfloor W_i + \tau_{\ell-1} \rfloor, \quad i = 1, \ldots, k$.<br>
13: $\quad$ $\theta_{i,j}^\ell \leftarrow \min\{c_j, \max\{0, B_i^\ell - L_j\}\}, \quad 1 \le i \le j \le k$.<br>
14: $\quad$ $\theta_{i,j}^\ell \leftarrow 0, \quad 1 \le j < i \le k$.<br>
15: **end for**<br>
16: **return** $\boldsymbol{p}^*$ and $\Theta^1, \ldots, \Theta^d$.

**Example 1 (continued).** For $\boldsymbol{c} = (1,3,1)$ and $\boldsymbol{\pi} = (100,200,400)$, Step 1 gives $\boldsymbol{C} = (5,4,1)$, $N = 5$, and $\boldsymbol{L} = (0,1,4)$. Substituting $U = 2/3$ from Section 2.4 into (36) yields

$$W_1 = 5 - \frac{2}{3}\left[4\left(1 - \frac{100}{200}\right) + \left(1 - \frac{200}{400}\right)\right] = \frac{10}{3}, \tag{38}$$

$$W_2 = 5 - \frac{2}{3}\left(1 - \frac{200}{400}\right) = \frac{14}{3}, \qquad W_3 = 5. \tag{39}$$

The two non-integer cutoffs give the breakpoints

$$1 - \left(\frac{10}{3} - 3\right) = \frac{2}{3}, \qquad 1 - \left(\frac{14}{3} - 4\right) = \frac{1}{3}. \tag{40}$$

Sorting the breakpoints in Step 9 gives $\tau_0 = 0$, $\tau_1 = 1/3$, $\tau_2 = 2/3$, and $\tau_3 = 1$. Table 1 reports the probabilities and cutoff vectors obtained in Steps 11 and 12.

**Table 1.** Integer cutoff vectors and selection probabilities in Example 1

| $\ell$ | **Subinterval of** $\xi$ | $\boldsymbol{B}^{\ell}$ | $p_{\ell}^{*}$ |
| --- | --- | --- | --- |
| 1 | $[0,1/3)$ | $(3,4,5)$ | $1/3$ |
| 2 | $[1/3,2/3)$ | $(3,5,5)$ | $1/3$ |
| 3 | $[2/3,1)$ | $(4,5,5)$ | $1/3$ |

For the first cutoff vector, $\boldsymbol{B}^{1} = (3,4,5)$, Step 13 gives

$$\theta_{1,2}^{1} = \min\{3, \max\{0,3-1\}\} = 2, \tag{41}$$

$$\theta_{1,3}^{1} = \min\{1, \max\{0,3-4\}\} = 0, \tag{42}$$

$$\theta_{2,3}^{1} = \min\{1, \max\{0,4-4\}\} = 0. \tag{43}$$

Applying the same calculation to the remaining cutoff vectors gives

$$\Theta^{1} = \begin{pmatrix} 1 & 2 & 0 \\ 0 & 3 & 0 \\ 0 & 0 & 1 \end{pmatrix}, \qquad \Theta^{2} = \begin{pmatrix} 1 & 2 & 0 \\ 0 & 3 & 1 \\ 0 & 0 & 1 \end{pmatrix}, \qquad \Theta^{3} = \begin{pmatrix} 1 & 3 & 0 \\ 0 & 3 & 1 \\ 0 & 0 & 1 \end{pmatrix}. \tag{44}$$

Thus, $\boldsymbol{p}^{*} = (1/3,1/3,1/3)$. One of the three matrices is selected with equal probability before the first arrival and retained throughout the arrival sequence. By Theorem 4, the resulting RCT policy attains the optimal randomized competitive ratio of $2/3$. Relative to the optimal deterministic competitive ratio of $3/5$, the improvement is $1/15$, or approximately 6.67 percentage points.

## 4.2. Optimality and support size

We are now ready to establish the optimality of a randomized CT in the following theorem.

**Theorem 4 (Optimal randomization).** Against an oblivious adversary, the policy in (36)–(37) attains

$$z_{\mathrm{RCT}}^{\star} = C\mathrm{R}_{\mathrm{R}}^{\star} = U. \tag{45}$$

Its distribution has at most $k$ distinct matrices.

**Proof.** We first verify that the cutoffs in (36) define admissible threshold matrices after rounding. We then prove the competitive guarantee for rational profits by considering a system in which each resource unit and each request is replicated the same number of times. This construction allows us to apply Theorem 2 to a single deterministic policy while evaluating all realizations of the randomized policy on the same arrival sequence.

For each starting size $i$, the definition of $U$ in (9) gives

$$U \sum_{h=i+1}^{k} C_h \left(1 - \frac{\pi_{h-1}}{\pi_h}\right) \leq (1 - U) C_i, \tag{46}$$

Substituting this inequality into (36) and using $N - L_i = C_i$ yields $W_i - L_i \geq U C_i$. Furthermore, $W_k = N$ and, for $i < k$,

$$W_{i+1} - W_i = U C_{i+1} \left(1 - \frac{\pi_i}{\pi_{i+1}}\right) \geq 0. \tag{47}$$

Applying the preceding lower bound to $W_{i+1} - L_{i+1}$ and subtracting the increment in (47), we obtain

$$W_i - L_{i+1} \geq U C_{i+1} \frac{\pi_i}{\pi_{i+1}} \geq 0. \tag{48}$$

Thus $W_i \geq L_{i+1}$ for every $i$, including $i = k$. Since all class boundaries are integers, rounding with a common shift preserves these inequalities as well as the ordering of the cutoffs. The resulting matrices are therefore admissible.

Suppose first that all request profits are rational. By (9) and (36), there exists a positive integer $D$ such that $DW_i$ is an integer for each $i$. Multiply all capacities by $D$ and consider the deterministic policy with cutoffs $DW_i$. The value of $U$ is unchanged, since both the numerator and denominator of each ratio in (9) are multiplied by $D$.

Consider a saturated sequence for the enlarged system. If its first block has size $v$, the policy accepts $D(W_v - L_v) \geq DUC_v$ requests. If a block of size $v$ follows one of size $u < v$, all positions in $(DL_u, DW_u]$ are occupied and no position above $DW_u$ has been used. Thus the new block contributes $D\min\{W_v - L_v, W_v - W_u\}$ matches. To bound the second term, observe that

$$\begin{gathered} W_v - W_u = U \sum_{h=u+1}^{v} C_h \left(1 - \frac{\pi_{h-1}}{\pi_h}\right) \\ \geq U C_v \sum_{h=u+1}^{v} \left(1 - \frac{\pi_{h-1}}{\pi_h}\right) \geq U C_v \left(1 - \frac{\pi_u}{\pi_v}\right). \end{gathered} \tag{49}$$

The first inequality follows from $C_h \geq C_v$ for $h \leq v$. For the second, replacing each denominator $\pi_h$ in $(\pi_h - \pi_{h-1})/\pi_h$ by $\pi_v$ gives a telescoping sum. Since $W_v - L_v \geq UC_v$, the profit earned in the new block is at least $UDC_v(\pi_v - \pi_u)$. By (19), this is $U$ times the increase in offline optimal profit. Summing over the blocks and applying Theorem 2 shows that the enlarged deterministic policy guarantees $U$ on every arrival sequence.

We next relate this deterministic policy to the proposed RCT policy. For an arbitrary sequence $r$, let $r^D$ be obtained by replacing each request by $D$ consecutive copies, referred to as a batch. Number the positions within each class in the order in which the policy uses them. Partition the enlarged system into $D$ groups by placing position $h + D(a - 1)$ in group $h$, where $1 \leq h \leq D$ and $1 \leq a \leq N$. Each group contains the original number of units of every class. In local coordinates $a$, the interval $(DL_i, DW_i]$ in group $h$ is precisely $(L_i, \lfloor W_i + \xi_h \rfloor]$, where $\xi_h = (D - h)/D$.

We claim that each batch uses the first eligible free position in every group in which such a position exists. To prove the claim, let $x < y$ be the positions used by two successive copies of the same request. All positions strictly between $x$ and $y$ were occupied before the batch began. Consider an earlier batch that occupied one of these positions. Since $x$ was then free, the lower endpoint of its eligible interval must have been at least $x$. Otherwise, the policy would have used $x$ before any intervening position. The earlier batch therefore had a larger request size, and the monotonicity of the cutoffs implies that its eligible interval included $y$. As $y$ remained free, the earlier batch must have assigned all $D$ copies strictly between $x$ and $y$. It follows that $y - x - 1$ is a multiple of $D$. Hence successive assignments in a batch visit consecutive groups in cyclic order. A batch that is fully accepted visits each group once. If fewer than $D$ copies are accepted, all eligible positions have been exhausted before any group is visited twice. In either case, the first free eligible position of every group that can serve the request is used. Induction over the batches now shows that the assignments in group $h$ coincide with those of the original policy $A_h$ with shift $\xi_h$ on $r$.

Let $A^D$ and $\mathrm{OPT}^D$ denote the enlarged policy and its offline benchmark. Replicating an offline optimal matching for $r$ in each group gives a feasible matching for $r^D$. Combining this observation with the guarantee for $A^D$ yields

$$\frac{1}{D} \sum_{h=1}^{D} b_{A_h}(r) = \frac{b_{A^D}(r^D)}{D} \geq U \frac{b_{\mathrm{OPT}^D}(r^D)}{D} \geq U b_{\mathrm{OPT}}(r). \tag{50}$$

Since each $DW_i$ is an integer, every rounded cutoff is constant on each interval $[\xi_h, \xi_h + 1/D)$. These intervals partition $[0,1)$ and have equal length. The left-hand side of (50) is therefore the expected profit of the RCT policy on $r$.

For arbitrary real profits, choose a sequence of strictly increasing positive rational profit vectors converging to $\boldsymbol{\pi}$. By (9) and (36), the corresponding bounds and cutoffs converge to $U$ and $W_i$, respectively. For every shift outside the finite set of limiting breakpoints, the rounded cutoffs eventually coincide with the limiting rounded cutoffs. On a fixed input, the profits are uniformly bounded, and the offline optimum is the maximum of finitely many continuous functions of the profits. The dominated convergence theorem therefore extends the guarantee to real profits. Theorem 1 proves optimality. Finally, $W_k = N$ is integral and each of the other $k - 1$ cutoffs changes at most once as the shift increases from zero to one. Thus at most $k$ distinct matrices are required. ■

Theorem 4 establishes that an optimal randomized online algorithm can be implemented by randomizing over at most $k$ deterministic CT policies. A natural question is whether the same competitive guarantee can always be attained using fewer deterministic policies, particularly if policies outside the CT class are allowed. The following theorem shows that the support bound of $k$ is tight in the worst case, even when randomization over unrestricted deterministic online algorithms is permitted.

**Theorem 5 (Sharp support bound).** For every $k \geq 1$, some instances require at least $k$ deterministic policies in any optimal mixture, even if those policies may use the entire arrival history.

**Proof.** Consider an instance with a single resource unit belonging to class $k$. Every request is compatible with this unit, and (9) reduces to

$$U = \frac{1}{1 + \sum_{i=2}^{k} \left(1 - \frac{\pi_{i-1}}{\pi_i}\right)}. \tag{51}$$

Consider the sequence consisting of one request of each size in increasing order. Let $\alpha_i$ denote the probability that an optimal randomized policy accepts request $i$. Since the sequence may end after any request $m$, the expected profit $F_m = \sum_{i=1}^{m} \pi_i \alpha_i$ must be at least $U\pi_m$. On the other hand, at most one request can be accepted. Applying the same summation as in (12), we obtain

$$1 \geq \sum_{i=1}^{k} \alpha_i = \frac{F_k}{\pi_k} + \sum_{i=1}^{k-1} \left(\frac{1}{\pi_i} - \frac{1}{\pi_{i+1}}\right) F_i \geq U \left[1 + \sum_{i=2}^{k} \left(1 - \frac{\pi_{i-1}}{\pi_i}\right)\right] = 1. \tag{52}$$

Since the first and last expressions in (52) are equal, each inequality must hold with equality. All coefficients of $F_m$ are strictly positive. Consequently, $F_m = U\pi_m$ for every $m$. Subtracting consecutive equalities and using $F_0 = \pi_0 = 0$ gives

$$\alpha_i = U \left(1 - \frac{\pi_{i-1}}{\pi_i}\right) > 0, \qquad 1 \leq i \leq k. \tag{53}$$

Thus every request in this one sequence must be accepted with positive probability. Each deterministic policy, regardless of its decision rule, can accept at most one of them. Any optimal mixture must therefore contain at least $k$ deterministic policies. ■

## 4.3. The value of randomization

Theorem 4 identifies what can be gained by randomizing. The next result relates this gain to the integrality restrictions in Section 3.4.

**Proposition 2 (Integrality gap and rounding).** Let $z_{\mathrm{LP}}^{\star}$ be the optimal value of the linear relaxation of (29)–(34), and let $\Theta$ be an optimal real threshold matrix. Then

$$z_{\mathrm{LP}}^{\star} = z_{\mathrm{RCT}}^{\star} = U. \tag{54}$$

Rounding every entry down yields a feasible deterministic CT matrix satisfying

$$0 \le U - z_{\mathrm{CT}}^{\star} \le U - \mathrm{CR}\left(A_{\lfloor \overline{\Theta} \rfloor}\right) \le \frac{k-1}{c_k}. \tag{55}$$

**Proof.** Consider the distribution of threshold matrices constructed in Theorem 4. For a fixed saturated sequence, the profit in (18) is linear in the entries of the matrix. Its expected value is therefore the profit expression evaluated at the mean matrix. Since the distribution guarantees $U$ on every sequence, all paths starting at zero have nonnegative length at the mean matrix and $z = U$. The mean matrix satisfies the relaxed threshold constraints, and the shortest distances provide feasible values for the variables $\rho_i$. Hence $z_{\mathrm{LP}}^{\star} \ge U$.

To prove the reverse inequality, let $\Theta$ be an optimal solution of the relaxation and choose $t$ attaining the minimum in (9). Consider the path $0, t, t+1, \ldots, k$. With $h_t = 0$ and $h_i = i - 1$ for $i > t$, let $y_i$ denote the sum of the threshold increments on the arc entering $i$. Summing first over the arcs for each class $j$ gives

$$y_i = \sum_{j=i}^{k} \left(\theta_{i,j} - \theta_{h_i,j}\right) \ge 0, \qquad \sum_{i=t}^{k} y_i = \sum_{j=t}^{k} \left(\theta_{j,j} - \theta_{0,j}\right) = C_t. \tag{56}$$

For each $m = t, \ldots, k$, summing (32) along the part of this path ending at $m$ and applying (30) and (31) yields

$$\sum_{i=t}^{m} \pi_i \, y_i \ge z_{\mathrm{LP}}^{\star} \left( C_t \pi_t + \sum_{i=t+1}^{m} C_i \, (\pi_i - \pi_{i-1}) \right). \tag{57}$$

The left-hand side is a cumulative profit of the same form as $F_m$ in (11). Multiplying these inequalities by $1/\pi_m - 1/\pi_{m+1}$ for $m < k$ and by $1/\pi_k$ for $m = k$, and summing as in (12), we obtain

$$C_t \ge z_{\mathrm{LP}}^{\star} \left( C_t + \sum_{i=t+1}^{k} C_i \left( 1 - \frac{\pi_{i-1}}{\pi_i} \right) \right), \tag{58}$$

Since $t$ minimizes the expression in (9), this proves $z_{\mathrm{LP}}^{\star} \le U$. Together with Theorem 4 and the first part of the proof, this establishes (54).

It remains to bound the loss due to rounding. Let $e_{i,j} = \theta_{i,j} - \lfloor \theta_{i,j} \rfloor$. Rounding down preserves the ordering of the entries in each column and leaves the integer diagonal unchanged. For a saturated sequence $r_S$, let $m = \max S$ and fix a class $j$. Denote the elements of $S$ that do not exceed $j$ by $i_1 < \cdots < i_s$. If $s > 0$, subtracting the rounded contribution of class $j$ in (18) from its fractional contribution and collecting the coefficients of the errors gives

$$\pi_{i_s} e_{i_s,j} + \sum_{\ell=1}^{s-1} \left(\pi_{i_\ell} - \pi_{i_{\ell+1}}\right) e_{i_\ell,j} \le \pi_m. \tag{59}$$

Indeed, every coefficient in the sum is negative and $0 \le e_{i_s,j} < 1$. Classes with $s = 0$ contribute no loss, and the only usable threshold in class 1 is integral. Thus the total decrease is at most $(k-1)\pi_m$. As block $P_m$ alone yields an offline profit of at least $c_k \pi_m$, the ratio on any saturated sequence decreases by at most $(k-1)/c_k$. Applying Theorem 2 to the rounded matrix and using the optimality of $z_{\mathrm{CT}}^{\star}$ proves (55). ■

By Theorems 3 and 4, the additive integrality gap equals the improvement in the optimal competitive ratio attributable to randomization. In Example 1 this gain is $2/3 - 3/5 = 1/15$. Multiplying all capacities by the same positive integer leaves (9) unchanged and reduces the upper bound in (55) by the same factor.

# 5. Resource flexibility and revenue management

Sections 3 and 4 establish optimal threshold policies for a given distribution of capacity across resource classes. In the parcel locker application, however, the operator may need first to decide how many compartments of each size to install. For a fixed total number of compartments, let us see how their size distribution affects the fraction of the offline optimal profit that can be guaranteed.

Replacing a small compartment with a medium one expands the set of feasible assignments for both the online and offline decision makers. The offline decision maker, however, can exploit this additional flexibility with full knowledge of future arrivals. Whether greater resource flexibility improves the competitive guarantee is therefore unclear.

Throughout this section, $U(\boldsymbol{c})$ denotes the optimal randomized competitive ratio established in Theorem 4 for a capacity vector $\mathbf{c}$**.** The analysis begins with the special case of classical single-leg revenue management and examines the relationship between the proposed RCT policy and the randomized rounding procedure of Lan et al. (2008). It is then shown that, for fixed total capacity and request profits, the single-leg problem yields the lowest optimal randomized competitive ratio. Nevertheless, transferring capacity from a lower resource class to a higher one can improve this ratio under certain conditions. The section characterizes these conditions and examines the influence of profit heterogeneity on the competitive guarantee.

## 5.1. Single-leg revenue management

Suppose that all $N$ compartments are large enough to accommodate the largest parcel. The operator then faces the same acceptance decision as an airline selling $N$ seats on a single flight at $k$ fares. In either application, accepting a request leaves one fewer unit available to every subsequent request. With $\boldsymbol{c} = (0, \ldots, 0, N)$, only the last column of the CT matrix affects assignments. Its entries are nested booking limits on total occupancy.

**Corollary 1 (Optimal competitive policies for a single pool).** For $\boldsymbol{c} = (0, \ldots, 0, N)$, the optimal randomized ratio is

$$U = \left(1 + \sum_{i=2}^{k} \left(1 - \frac{\pi_{i-1}}{\pi_i}\right)\right)^{-1}. \tag{60}$$

An optimal deterministic policy uses integer nested booking limits obtained from Theorem 3. An optimal randomized policy draws one uniform shift on $[0,1)$ and uses

$$\theta_{i,k}(\xi) = \left\lfloor NU \left(i - \sum_{h=1}^{i-1} \frac{\pi_h}{\pi_{h+1}}\right) + \xi \right\rfloor, \qquad 1 \le i \le k. \tag{61}$$

**Proof.** Since every unit belongs to class $k$, we have $C_i = N$ for all $i$. The numerator in (9) is therefore independent of $t$, and the denominator is largest for $t = 1$ because all profit increments are positive. Cancelling $N$ gives (60). Furthermore, $L_i = 0$ for every $i \le k$, so the cutoffs of Theorem 3 are precisely nested booking limits for the single pool. For the randomized policy, substituting (60) into (36) gives $W_1 = NU$. Each subsequent increment is $W_i - W_{i-1} = NU(1 - \pi_{i-1}/\pi_i)$. Summing these increments and applying (37) yields (61), whose optimality follows from Theorem 4. ■

Expression (60) coincides with the continuous multifare result of Ball and Queyranne (2009) and the randomized indivisible-unit specialization of Lan et al. (2008). The number of seats affects the booking limits in (61) but drops out of (60). Doubling the number of seats therefore doubles each fractional limit without changing the optimal ratio. Even with a single seat, an optimal policy may require all $k$ outcomes by Theorem 5.

**Example 2 (Five seats).** Consider a flight with five seats and fares $\boldsymbol{\pi} = (100,200,400)$, equal to the profits in Example 1. Equations (60) and (61) give $U = 1/2$ and fractional booking limits $(2.5,3.75,5)$. The common shift yields the integer limits $(2,3,5)$, $(2,4,5)$, and $(3,4,5)$ with probabilities $1/4$, $1/4$, and $1/2$, respectively. When all three saturated blocks arrive in increasing fare order, the corresponding revenues are 1,200, 1,000, and 900. The expected revenue is therefore 1,000, half the offline optimal revenue of 2,000.

The deterministic limits $(3,4,5)$ guarantee $0.45$, as verified by the seven paths in Table B.2. To guarantee a larger ratio, an algorithm would have to accept at least three low-fare requests in the first block and earn more than 450 by the end of the second. If three or four low-fare requests are accepted, at least one intermediate-fare request is then necessary. If five are accepted, no seat remains. In each case the final revenue is at most 900, whereas the offline optimal revenue is 2,000. Hence no deterministic policy can improve on $0.45$.

The booking limits in Example 2 also illustrate the connection between our rounding procedure and that of Lan et al. (2008). The successive differences between the fractional limits, starting from zero, give the bucket sizes $(2.5,1.25,1.25)$. Our policy rounds the cumulative limits using a common shift. Lan et al. (2008, Proposition 4 and Online Appendix G) establish the existence of an optimal randomized policy for indivisible seats and give a system of equations for the probabilities of the rounded bucket allocations.

In Example 2, these equations determine a unique distribution, which coincides with the one induced by the common shift. When several distributions satisfy the equations, each preserves the expected size of every bucket, but the buckets rounded up together may differ. Theorem 6 shows why this choice matters both for nested classes of vertices and for a single flight with bounded demand.

**Theorem 6 (Randomized rounding of optimal continuous policies).** Let $\boldsymbol{x} = (x_1, \ldots, x_k)$ be a nonnegative vector of continuous bucket sizes satisfying $\sum_{i=1}^{k} x_i = N$, and define

$$\mathcal{Y}(\boldsymbol{x}) = \left\{ \boldsymbol{y} \in \mathbb{Z}_{\geq 0}^{k} : \lfloor x_i \rfloor \leq y_i \leq \lceil x_i \rceil, \quad i = 1, \ldots, k, \quad \sum_{i=1}^{k} y_i = N \right\}. \tag{62}$$

Using the increasing order of request profits adopted in this paper, the system of Lan et al. (2008, Online Appendix G, (39)–(41)) can equivalently be written as

$$\sum_{\boldsymbol{y} \in \mathcal{Y}(\boldsymbol{x})} p_{\boldsymbol{y}}\, y_i = x_i \quad (i = 1, \ldots, k), \qquad \sum_{\boldsymbol{y} \in \mathcal{Y}(\boldsymbol{x})} p_{\boldsymbol{y}} = 1, \qquad p_{\boldsymbol{y}} \geq 0 \quad \left(\boldsymbol{y} \in \mathcal{Y}(\boldsymbol{x})\right), \tag{63}$$

where $p_{\boldsymbol{y}}$ denotes the probability of selecting the integer bucket allocation $\boldsymbol{y}$ before the first arrival. Then the following statements hold.

**(i)** For any admissible capacity vector $\boldsymbol{c}$, let $x_i = W_i - W_{i-1}$ for $i = 1, \ldots, k$, where $W_0 = 0$ and $W_i$ is given by (36). The distribution of integer bucket allocations induced by the optimal RCT policy of Theorem 4 satisfies (63).

**(ii)** For $\boldsymbol{x}$ defined in part (i), there exist instances with nested classes of vertices for which the recursive procedure of Lan et al. (2008) generates a solution to (63) with competitive ratio strictly smaller than $U(\boldsymbol{c})$ when the cumulative cutoffs $B_i = \sum_{h=1}^{i} y_h$ are used to set the thresholds for higher classes as in (37), with priority given to the request’s own class.

**(iii)** Even in the single-leg problem of Lan et al. (2008) with zero demand lower bounds and finite upper bounds, there exist instances for which (63), applied to the optimal continuous allocation, admits both optimal and strictly suboptimal randomized booking policies. All solutions in these instances attain the optimal continuous ratio on every category-dominant stream (CAST).

**Proof.** **(i)** Let $\xi$ be uniformly distributed on $[0,1)$ and set $B_i = \lfloor W_i + \xi \rfloor$ for $i = 0, \ldots, k$. The number of units allocated to bucket $i$ is the difference between two successive rounded cutoffs. Denoting the fractional part of $a$ by $\{a\} = a - \lfloor a \rfloor$, we obtain

$$Y_i = B_i - B_{i-1} = \lfloor x_i + \{W_{i-1} + \xi\} \rfloor \in \{\lfloor x_i \rfloor, \lceil x_i \rceil\}. \tag{64}$$

Since $B_0 = 0$ and $B_k = N$, the bucket sizes sum to $N$. Thus $\boldsymbol{Y}$ belongs to $\mathcal{Y}(\boldsymbol{x})$. Moreover, $\lfloor a + \xi \rfloor$ equals $\lfloor a \rfloor + 1$ with probability $\{a\}$ and $\lfloor a \rfloor$ otherwise. Consequently, $\mathbb{E}[B_i] = W_i$, and $\mathbb{E}[Y_i] = W_i - W_{i-1} = x_i$. This proves that $p_{\boldsymbol{y}} = \Pr(\boldsymbol{Y} = \boldsymbol{y})$ satisfies (63).

**(ii)** Consider an instance with $\boldsymbol{c} = (0,2,0,1)$ and $\boldsymbol{\pi} = (1,2,4,8)$. The cumulative capacities are $\boldsymbol{C} = (3,3,1,1)$. Substituting these values into (9) and (36) gives

$$U(\boldsymbol{c}) = \frac{6}{11}, \qquad \boldsymbol{W} = \frac{1}{11}(18,27,30,33), \qquad \boldsymbol{x} = \frac{1}{11}(18,9,3,3). \tag{65}$$

Let $f_i = x_i - \lfloor x_i \rfloor$. Since $\lfloor \boldsymbol{x} \rfloor = (1,0,0,0)$ and $\boldsymbol{f} = (7,9,3,3)/11$, exactly two buckets must be rounded up. Let $S$ denote the selected pair, $y_i^S = \lfloor x_i \rfloor + \mathbf{1}_{\{i \in S\}}$, and $q_S$ the probability of choosing $S$. System (63) requires that the probability of including bucket $i$ be $f_i$. It leaves some freedom in the choice of the pairs.

For each pair $S$, define $B_i^S = \sum_{h=1}^{i} y_h^S$. As in Section 2.2, requests have priority in their own class. Hence $\theta_{i,i}^S = c_i$, and for $j > i$ we set

$$\theta_{i,j}^S = \min\{c_j, \max\{0, B_i^S - L_j\}\}. \tag{66}$$

Consider the saturated sequence $P_1 P_2 P_3$, consisting of three requests of size 1, three of size 2, and one of size 3. Table 2 gives the resulting assignments under the common shift distribution $\boldsymbol{q}^\star$ and an alternative distribution $\boldsymbol{q}$. The last column lists request sizes in the order of acceptance.

**Table 2.** Bucket pairs, cumulative cutoffs, and CT profits for the instance in Theorem 6(ii)

| $S$ | $\boldsymbol{B}^S$ | $22q_S^*$ | $22q_S$ | **Profit** | **Accepted sizes** |
|---|---|---|---|---|---|
| {1, 2} | (2, 3, 3, 3) | 10 | 11 | 4 | 1, 1, 2 |
| {1, 3} | (2, 2, 3, 3) | 4 | 3 | 6 | 1, 1, 3 |
| {1, 4} | (2, 2, 2, 3) | 0 | 0 | 2 | 1, 1 |
| {2, 3} | (1, 2, 3, 3) | 2 | 2 | 7 | 1, 2, 3 |
| {2, 4} | (1, 2, 2, 3) | 6 | 5 | 3 | 1, 2 |
| {3, 4} | (1, 1, 2, 3) | 0 | 1 | 3 | 1, 2 |

For either distribution, summing the probabilities over pairs containing a given bucket gives $(14,18,6,6)/22 = \boldsymbol{f}$. Thus both distributions satisfy (63). The difference is particularly apparent for $S = \{3,4\}$. After the first acceptance, the policy assigns a size-2 request to the remaining class-2 unit by exact-size priority. Since $B_3^S = 2$, the size-3 request cannot use class 4. Under the common shift, this pair has probability zero because $W_2 = 27/11$ implies $B_2 \in \{2,3\}$.

An offline optimal matching accepts two requests of size 2 and one of size 3, earning 8. The expected profit under $\boldsymbol{q}^{\star}$ is $96/22$, giving a ratio of $6/11$. Under $\boldsymbol{q}$, the ratio on the same sequence is

$$\frac{11(4) + 3(6) + 2(7) + 5(3) + 1(3)}{22 \cdot 8} = \frac{47}{88} < \frac{6}{11} = U(\boldsymbol{c}). \tag{67}$$

To complete part (ii), we verify that the recursion in Lemma 1 of Online Appendix G of Lan et al. (2008) can produce $\boldsymbol{q}$. Since Lan et al. (2008) index fare classes in decreasing order of profit and their recursion conditions initially on the last bucket, the first step under the indexing convention adopted in this paper conditions on whether bucket 1 is rounded up. For $i = 2,3,4$, set $t_i = f_1 f_i - q_{\{1,i\}}$. Direct substitution gives $\boldsymbol{t} = (5,9,42)/242$, which satisfies the requirements of the recursion,

$$\sum_{i=2}^{4} t_i = f_1(1 - f_1), \qquad 0 \le t_i \le \min\{f_1 f_i, (1 - f_1)(1 - f_i)\}. \tag{68}$$

Conditional on including bucket 1, the inclusion probability of bucket $i$ is $f_i - t_i/f_1 = q_{\{1,i\}}/f_1$. Conditional on excluding it, this probability is $f_i + t_i/(1 - f_1)$. In the first case exactly one of the three remaining buckets is selected, and in the second exactly one is omitted. The conditional inclusion probabilities therefore determine both distributions uniquely. Combining them as in equation (44) of Online Appendix G of Lan et al. (2008) gives $\boldsymbol{q}$.

**(iii)** Consider a flight with two seats and four fares $\boldsymbol{\pi} = (8,32,33,198)$. Let the lower demand bounds be zero and the upper bounds be $(2,2,2,1)$. The $j$th CAST consists of the first $j$ fare classes at their upper bounds in increasing fare order. The corresponding offline revenues are $\boldsymbol{V} = (16,64,66,231)$. Setting $V_0 = 0$ and applying Corollary 1 of Lan et al. (2008), we obtain the optimal continuous ratio $z$ and bucket allocation $\boldsymbol{x}$ as follows.

$$g_i = \frac{V_i - V_{i-1}}{\pi_i}, \qquad z = \frac{2}{\sum_i g_i} = \frac{66}{145}, \qquad \boldsymbol{x} = z\boldsymbol{g} = \frac{1}{145}(132,99,4,55). \tag{69}$$

Table 3 compares two distributions on pairs of buckets. The last column reports the revenue on the admissible sequence $I = (8,8,32,32,198)$, in which no request at fare 33 arrives.

**Table 3.** Booking limits and revenues on sequence $I$ in Theorem 6(iii)

| $S$ | $\boldsymbol{B}^S$ | $145q_S^*$ | $145q_S$ | **Revenue on** $I$ |
| --- | --- | --- | --- | --- |
| {1, 2} | (1, 2, 2, 2) | 86 | 90 | 40 |
| {1, 3} | (1, 1, 2, 2) | 4 | 0 | 206 |
| {1, 4} | (1, 1, 1, 2) | 42 | 42 | 206 |
| {2, 3} | (0, 1, 2, 2) | 0 | 0 | 230 |
| {2, 4} | (0, 1, 1, 2) | 13 | 9 | 230 |
| {3, 4} | (0, 0, 1, 2) | 0 | 4 | 198 |

Under both distributions the inclusion probabilities equal $\boldsymbol{x}$, so both satisfy (63). The recursion in part (ii) produces $\boldsymbol{q}$ with $\boldsymbol{t} = (18{,}528{,}1170)/145^2$. On the $j$th CAST, each of the first $j$ buckets is filled, since each bucket contains at most one seat. Thus every solution to (63) earns expected revenue $\sum_{i=1}^{j} \pi_i x_i = zV_j$ on this stream. On $I$, however, the offline optimum is $32 + 198 = 230$, and the ratio under $\boldsymbol{q}$ is

$$\frac{90(40) + 42(206) + 9(230) + 4(198)}{145 \cdot 230} = \frac{7557}{16675} < \frac{66}{145}. \tag{70}$$

We next show that $\boldsymbol{q}^\star$ guarantees at least $z$ times the offline optimal revenue on every admissible sequence. Applying a single uniform shift to the cumulative limits $\boldsymbol{w} = (132{,}231{,}235{,}290)/145$ gives the probabilities in Table 3, with breakpoints $13/145$, $55/145$, and $59/145$. For arrivals in nondecreasing fare order, let $d_i$ be the number of requests at fare $i$ and let $a_i$ and $A_i$ be the cumulative sales through this fare under the continuous and rounded limits, respectively. With $a_0 = A_0 = 0$, the two sales processes satisfy

$$a_i = \min\{w_i, a_{i-1} + d_i\}, \qquad A_i = \min\{\lfloor w_i + \xi \rfloor, A_{i-1} + d_i\}. \tag{71}$$

Since $d_i$ is integral, $\lfloor a_{i-1} + \xi \rfloor + d_i = \lfloor a_{i-1} + d_i + \xi \rfloor$. Induction in (71) therefore gives $A_i = \lfloor a_i + \xi \rfloor$. Taking expectations shows that the expected sales at each fare equal the corresponding continuous sales. Thus $\boldsymbol{q}^\star$ earns the continuous revenue on every nondecreasing sequence. By Proposition 1 of Lan et al. (2008), this order minimizes revenue for each fixed standard-nesting booking policy with a given demand profile. The same order therefore minimizes expected revenue under the mixture, whereas the offline revenue is independent of order. It follows that $\boldsymbol{q}^\star$ guarantees $z$.

Finally, consider an arbitrary online policy with guarantee $v$, and let $s_i$ denote its expected sales at fare $i$ on the longest CAST. Since the remaining CASTs are prefixes of this stream, $\sum_{i=1}^{j} \pi_i s_i \geq vV_j$ for $j = 1, \ldots, 4$. Multiplying these inequalities by $1/\pi_j - 1/\pi_{j+1}$ for $j < 4$ and by $1/\pi_4$ for $j = 4$, and summing, gives

$$2 \geq \sum_{i=1}^{4} s_i \geq v \sum_{i=1}^{4} g_i, \qquad v \leq z. \tag{72}$$

Thus $\boldsymbol{q}^\star$ is optimal, whereas $\boldsymbol{q}$ is strictly suboptimal. In fact, since expected revenue on $I$ is linear in the mixing probabilities, every convex combination of $\boldsymbol{q}$ and $\boldsymbol{q}^\star$ sufficiently close to $\boldsymbol{q}$ is also strictly suboptimal and still attains $z$ on every CAST. ■

The two policies in Table 3 earn the same expected revenue on every CAST. Their performance differs when the sequence skips fare 33 and proceeds directly from 32 to 198. The common shift resolves the ambiguity in the rounding equations by specifying which buckets are rounded up together. We now use the resulting optimal guarantee to compare resource configurations.

## 5.2. How flexibility affects the guarantee

Examples 1 and 2 have the same total capacity and the same request profits. Yet an optimal randomized policy guarantees $2/3$ of the offline optimal profit for the locker and only $1/2$ for the flight. To see why compatibility matters, consider a small parcel assigned to the small compartment. Even with advance knowledge of all arrivals, the operator could never use that compartment for a large parcel. By contrast, any seat sold at the lowest fare could have accommodated a passenger paying the highest fare.

To quantify this difference, let $a_h = 1 - \pi_{h-1}/\pi_h$ for $h \geq 2$. For each starting size $t$, we can separate the relative profit increments from the capacities in (9) by writing

$$H_t = \sum_{h=t+1}^{k} C_h \, a_h, \qquad R_t = \frac{H_t}{C_t}, \qquad U(\boldsymbol{c}) = \frac{1}{1 + \max_{t} R_t}. \tag{73}$$

In $R_t$, the weight $C_h/C_t$ on $a_h$ is the fraction of units compatible with size $t$ that can also serve size $h$. In a single pool every such weight equals one. The next result shows that this configuration is the unique minimizer of the optimal randomized competitive ratio.

**Proposition 3 (Full flexibility).** For fixed strictly increasing profits and total capacity $N$,

$$U(0, \ldots, 0, N) \leq U(c_1, \ldots, c_k), \tag{74}$$

with equality exactly when $c_k = N$.

**Proof.** Since every unit compatible with size $h > t$ is also compatible with size $t$, we have $C_h \leq C_t$. Moreover, $a_h > 0$ for every $h \geq 2$. Consequently, for any starting size $t$,

$$R_t = \sum_{h=t+1}^{k} \frac{C_h}{C_t} a_h \leq \sum_{h=t+1}^{k} a_h \leq \sum_{h=2}^{k} a_h. \tag{75}$$

For $t > 1$, the second inequality is strict because at least one positive term is omitted. For $t = 1$, equality in the first inequality requires $C_h = C_1 = N$ for every $h \geq 2$, which is equivalent to $c_k = N$. Hence the maximum of $R_t$ over $t$ is largest precisely when all units belong to class $k$. The result follows from (73) and Corollary 1. ■

Equivalently, full flexibility maximizes the smallest achievable worst-case relative regret $1 - U$. This conclusion concerns the share of the offline optimal profit that can be lost through lack of information. An operator can still implement every previously feasible assignment after enlarging a compartment. A lower competitive ratio is therefore consistent with a higher absolute profit.

Proposition 3 compares every design with the fully flexible one to answer whether the guarantee also decreases at each step as the operator replaces smaller compartments with larger ones.

## 5.3. Transferring capacity between classes

Figure 4 illustrates two possibilities for $\boldsymbol{\pi} = (100,200,400)$. In panel (a), the guarantee decreases at every step as the operator converts the locker in Example 1 into a single pool. In panel (b), converting a small compartment into a medium one raises the guarantee from $2/3$ to $10/13$ when the initial configuration is $(4,0,1)$. The same conversion lowers it from $2/3$ to $5/8$ when the initial configuration is $(1,3,1)$. Thus, even designs with the same initial guarantee can respond differently to the same change.

For the first transfer in Figure 4(b), $(C_1, C_2, C_3)$ changes from $(5,1,1)$ to $(5,2,1)$. The new medium compartment provides an alternative to the large compartment for a medium parcel. Accordingly, $R_2$ falls from $1/2$ to $1/4$. At the same time, a small parcel can now occupy one more compartment that could serve a medium parcel, so $R_1$ rises from $1/5$ to $3/10$. The larger of the two terms is now $R_1$. A second transfer increases it further, reducing the guarantee to $5/7$.

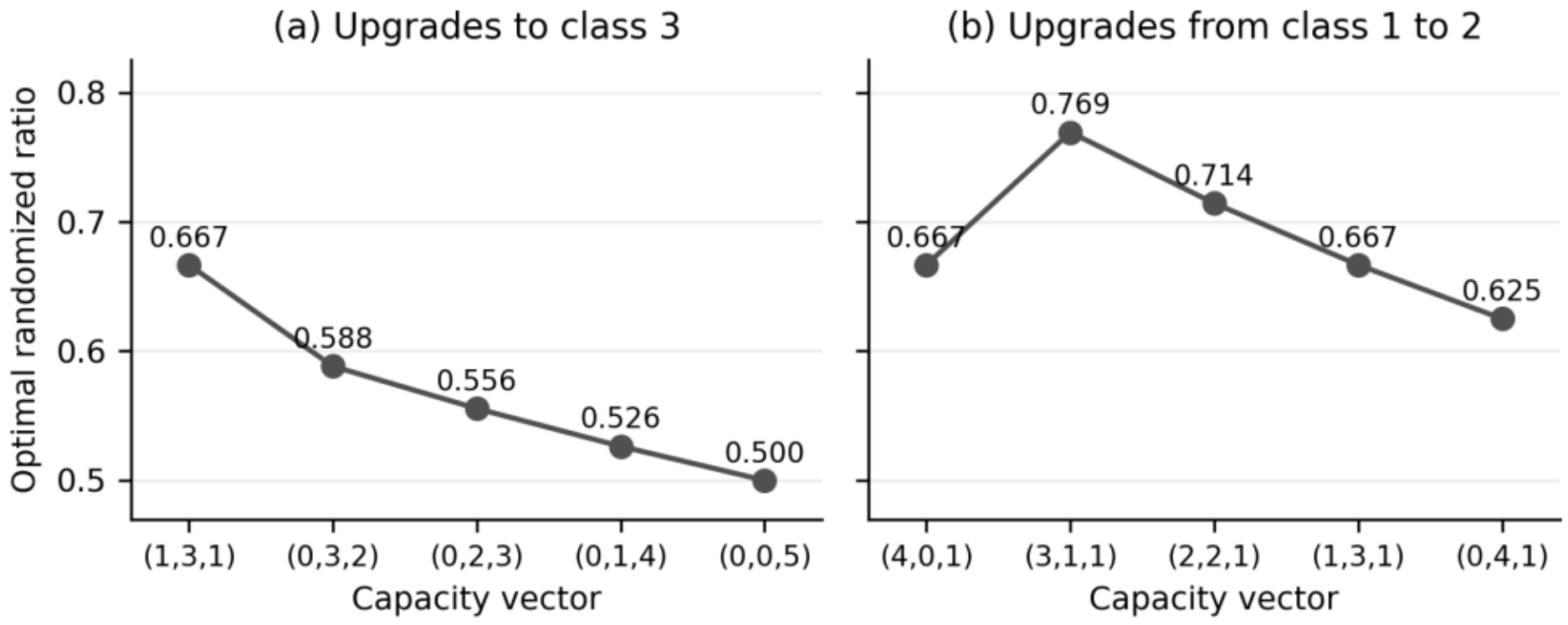

**Figure 4.** Optimal randomized competitive ratios along two sequences of capacity transfers for $N = 5$ and $\boldsymbol{\pi} = (100,200,400)$.

In Figure 4(b), once the guarantee begins to decline, it continues to do so. Theorem 7 shows that a decline can never be followed by an increase as long as the direction of transfer remains fixed.

**Theorem 7 (Capacity mixtures).** Extend (9) to nonnegative real capacities with $c_k > 0$. For any two such capacity vectors $\boldsymbol{c}, \boldsymbol{c}'$ and $0 \leq \lambda \leq 1$,

$$U(\lambda \boldsymbol{c} + (1 - \lambda)\boldsymbol{c}') \geq \min\{U(\boldsymbol{c}), U(\boldsymbol{c}')\}. \tag{76}$$

In particular, along a fixed transfer direction the ratio is weakly unimodal, including when restricted to integer transfers.

**Proof.** For a prescribed ratio $0 < z \leq 1$, the minimum in (9) is at least $z$ if and only if each of its terms is at least $z$. Since $C_t > 0$ for every $t$, multiplying each inequality by its denominator gives

$$U(\boldsymbol{c}) \geq z \quad \Leftrightarrow \quad (1 - z)C_t \geq z \sum_{h=t+1}^{k} C_h a_h \quad (t = 1, \ldots, k). \tag{77}$$

For fixed $z$, both sides of each inequality are linear in the capacity vector. Taking $z = \min\{U(\boldsymbol{c}), U(\boldsymbol{c}')\}$, we see that both vectors satisfy all the inequalities in (77). Hence every convex combination of these vectors satisfies them as well, establishing (76).

In particular, along any fixed transfer direction, the set of transfers attaining a given ratio or higher is an interval whenever it is nonempty. If the ratio were to decrease and subsequently increase, an intermediate point would have a smaller value than both endpoints of some interval, contradicting (76). The same argument applies when the transfer amounts are restricted to integers. ■

The inequalities in (77) characterize all designs that attain a prescribed guarantee. For a locker, only integer solutions are relevant. When the transfer is between adjacent classes, we can go further and determine exactly which transfers improve on the original design.

**Proposition 4 (Capacity transfers between adjacent classes).** Let $R^* = \max_t R_t$. Transfer $\delta$ units from class $i$ to class $i + 1$, where $1 \leq \delta \leq c_i$ and $i < k$. The ratio strictly improves if and only if $i + 1$ uniquely maximizes $R_t$ and

$$\delta < \min_{t \leq i} \frac{C_t(R^* - R_t)}{a_{i+1}}. \tag{78}$$

**Proof.** Let $R'_t$ denote the value of $R_t$ after the transfer. Of the cumulative capacities, only $C_{i+1}$ changes, increasing by $\delta$. For $t \leq i$, this increases $H_t$ by $\delta a_{i+1}$ and leaves $C_t$ unchanged. For $t = i + 1$, only the denominator changes. For $t > i + 1$, neither quantity changes. Substituting in (73) gives

$$R'_t = \begin{cases} R_t + \delta a_{i+1}/C_t, & t \leq i, \\ H_{i+1}/(C_{i+1} + \delta), & t = i + 1, \\ R_t, & t > i + 1. \end{cases} \tag{79}$$

A strict improvement occurs if and only if $R'_t < R^*$ for every $t$. Since only $R_{i+1}$ can decrease, it must be the unique maximizer before the transfer. In this case $R_{i+1} > 0$, and increasing its denominator strictly decreases its value. The terms with $t > i + 1$ are already strictly below $R^*$. For each $t \leq i$, the remaining requirement is $\delta < C_t(R^* - R_t)/a_{i+1}$. Taking the minimum of these bounds gives (78), proving both necessity and sufficiency. ■

For the locker $(4,0,1)$ in Figure 4(b), $R_2$ is the unique maximizer and the upper bound in (78) is $5(1/2 - 1/5)/(1/2) = 3$. Converting either one or two small compartments into medium ones improves the original guarantee. The first conversion gives the largest improvement. After three conversions the guarantee returns to $2/3$, and the fourth reduces it to $5/8$.

## 5.4. Profit heterogeneity

The transfer in Figure 4(b) changes the weights $C_h/C_t$ in (73) while leaving the relative profit increments unchanged. We now hold the capacities fixed. If only $a_h$ increases, each $R_t$ with $t < h$ increases in proportion to $C_h/C_t$, and the remaining terms are unchanged. Hence the optimal guarantee can only decrease or remain the same.

Changing an intermediate fare has a different effect. For instance, raising the fare of 200 in Example 2 widens the relative gap from 100 and narrows the relative gap to 400. We therefore ask how small the guarantee can be over all capacity vectors and intermediate fares when the number of classes and the two extreme fares are fixed. By Proposition 3, it suffices to consider a single pool.

**Proposition 5 (Bounds for a given fare range).** For $k \geq 2$, write $q = \pi_1/\pi_k$. Then

$$U(\boldsymbol{c}) \geq \frac{1}{1 + (k-1)(1 - q^{1/(k-1)})} > \frac{1}{k}. \tag{80}$$

The first bound is attained by a single pool and geometrically spaced profits.

**Proof.** By Proposition 3, it suffices to establish the bound for a single pool. Let $b_h = \pi_{h-1}/\pi_h$ for $h = 2, \ldots, k$. Since $\prod_{h=2}^{k} b_h = \pi_1/\pi_k = q$, the arithmetic–geometric mean inequality gives $\sum_{h=2}^{k} b_h \geq (k-1)q^{1/(k-1)}$. Substituting this lower bound into the denominator of (60) yields the first inequality in (80). Equality holds when all the ratios $b_h$ are equal, that is, when the profits form a geometric progression. Finally, $q > 0$ implies that the denominator of the bound is strictly smaller than $k$, proving the second inequality. ■

For a flight with three fares, the single-pool guarantee is smallest when the intermediate fare is the geometric mean of the other two. This gives precisely the fare of 200 in Example 2. To see how far the guarantee can fall when the fare range is unrestricted, take $\pi_i = a^{i-1}$ with $a > 1$ in a single pool. Equation (60) then gives

$$U = \left[1 + (k-1)\left(1 - \frac{1}{a}\right)\right]^{-1}. \tag{81}$$

As $a$ increases without bound, the ratio approaches $1/k$. Hence no larger lower bound depending only on $k$ is possible. With a single class, the ratio is always one.

Thus the guarantee of $1/2$ in Example 2 is the lowest attainable with three classes and profits ranging from 100 to 400. The locker in Example 1 raises this guarantee to $2/3$ solely through the distribution of its five compartments across sizes. The extent to which policies with stronger worst-case guarantees also earn higher profits under stochastic demand is an empirical question that we examine in Section 6.

# 6. Numerical experiments and managerial insights

The competitive ratios established in Sections 3 and 4 characterize performance under worst-case arrival sequences. To assess the benefits of threshold optimization and randomization, the competitive guarantees of FF, CT, and RCT are compared across 100 benchmark instances. The computational efficiency of the proposed solution methods is also evaluated. Finally, CT and RCT are compared with their dynamic counterparts, DCT and DRCT, and a dynamic programming benchmark under stochastic arrivals across different demand regimes, concentration levels, and arrival horizons.

## 6.1. Competitive performance and the value of randomization

The experiment comprises 100 benchmark instances, 25 for each $k \in \{2,3,4,5\}$. Each capacity was sampled independently and uniformly from the integers 0 through 30, excluding the all-zero vector. For each instance, $k$ distinct profits were sampled uniformly without replacement from the integers 1 through 1,001 and arranged in increasing order. The class counts in the tables refer to the benchmark groups. Table 4 compares the guarantee of FF with the optimal deterministic and randomized guarantees. The gain from randomization, measured in percentage points (pp), is

$$\Delta = 100(z_{\mathrm{RCT}}^{\star} - z_{\mathrm{CT}}^{\star}) = 100(U - z_{\mathrm{CT}}^{\star}). \tag{82}$$

**Table 4.** Mean competitive guarantees by number of resource classes

| Classes | Instances | FF | CT | RCT | Gain (pp) |
|---|---|---|---|---|---|
| 2 | 25 | 0.70178 | 0.83041 | 0.83796 | 0.755 |
| 3 | 25 | 0.48516 | 0.71366 | 0.72093 | 0.727 |
| 4 | 25 | 0.38732 | 0.64380 | 0.65038 | 0.659 |
| 5 | 25 | 0.32913 | 0.59252 | 0.59661 | 0.409 |
| **All** | **100** | **0.47585** | **0.69510** | **0.70147** | **0.637** |

Optimizing the thresholds raised the mean guarantee from 47.585% to 69.510%, accounting for 97.2% of the total improvement over FF. Randomization raised the mean to 70.147%. The additional gain was positive on every benchmark instance, with a median of 0.442 pp. The gain of 6.67 pp in Example 1 illustrates how much the benefit of randomization may vary across installations. For any given capacity and profit vectors, (54) and the deterministic formulation quantify this benefit before any arrivals are observed.

## 6.2. Computational efficiency

We compared the compact formulation with the count-based Benders method in Procedure A.2. Both used IBM ILOG CPLEX 22.1.0 with one thread, a 3,600-second time limit, and zero absolute and relative MIP gap tolerances on Intel Xeon Gold 6248R processors (3.00 GHz) with 64 GiB of RAM. Table 5 reports solution times for the two deterministic formulations and the time required to construct the full RCT distribution using exact rational arithmetic.

**Table 5.** Deterministic solution times (ms) and mean RCT construction times (μs)

| Classes | MILP mean | MILP median | Benders mean | Benders median | RCT mean (μs) |
|---|---|---|---|---|---|
| 2 | 37.495 | 7.838 | 91.441 | 33.973 | 11.529 |
| 3 | 29.809 | 8.601 | 108.874 | 103.749 | 19.635 |
| 4 | 33.197 | 10.138 | 250.523 | 245.030 | 35.925 |
| 5 | 419.161 | 19.253 | 4230.777 | 653.230 | 56.737 |
| **All** | **129.916** | **10.890** | **1170.404** | **183.708** | **30.96** |

Both deterministic methods agreed on all 100 optima. The compact formulation was faster on 90 instances, despite an average of only 4.77 cuts for the decomposition. The difference between mean and median times was largest for five classes. The reported deterministic times cover the two optimization methods, not the target test of Theorem 3.

Constructing the RCT distribution requires the bound, fractional cutoffs, distinct matrices and their probabilities. All 25 instances in each group used exactly $k$ matrices under Procedure 4. Theorem 5 concerns the number required in the worst case. Observing $k$ matrices in the constructed distribution does not establish minimality for each benchmark. Appendix B reports additional timings and exhaustive small-instance checks.

## 6.3. Performance under stochastic demand

The stochastic experiments allow the distribution of request sizes to change between two consecutive phases. Requests arrive independently within and across phases. At $T = 2N$, each phase contains $N$ arrivals. For size $i$, the uniform distribution (U), the distribution favoring small requests (S) and the distribution favoring large requests (L) are

$$f_i^{\mathrm{U}} = \frac{1}{k}, \qquad f_i^{\mathrm{S}} = \frac{(k+1-i)^{\beta}}{\sum_{j=1}^{k} j^{\beta}}, \qquad f_i^{\mathrm{L}} = \frac{i^{\beta}}{\sum_{j=1}^{k} j^{\beta}} \tag{83}$$

Each ordered pair defines a regime. For instance, SL favors small requests in the first phase and large requests in the second. The concentration parameter takes the values $\beta \in \{1,2,4,8\}$. Independent simulations generate 1,000 sequences for each combination of instance, regime and concentration. All policies face the same sequences. The policies observe neither the horizon nor the phase change.

As an additional benchmark, we consider the policy obtained by dynamic programming (DP) for an infinite horizon with undiscounted profits and no replenishment. Let $y_j$ denote the number of available units in class $j$. Under the positive probabilities in (83), every request size occurs infinitely often almost surely if arrivals continue indefinitely. For a state $\boldsymbol{y}$ and a compatible class $j \geq i$ with $y_j > 0$, the optimal value and the net gain from assigning a request of size $i$ to this class are

$$V(\boldsymbol{y}) = \sum_{j=1}^{k} \pi_j \, y_j, \qquad \pi_i + V(\boldsymbol{y} - \boldsymbol{e}_j) - V(\boldsymbol{y}) = \pi_i - \pi_j \leq 0 \tag{84}$$

where $\boldsymbol{e}_j$ denotes the $j$th unit vector. Each class-$j$ unit can earn at most $\pi_j$. Reserving it for a request of size $j$ attains this bound almost surely over the infinite horizon. Accepting whenever equality holds in (84) therefore yields a policy that serves a request only if a unit of its own class is available. We evaluate this policy on the same finite arrival sequences as CT, RCT, DCT, and DRCT.

For instance $a$, setting $g$ and replication $s$, let $r_{a,g,s}$ denote the common input. For policy $P$ and $R = 1{,}000$ replications, the score is

$$S_{a,g}(P) = 100 \, \frac{\sum_{s=1}^{R} u_P \, (r_{a,g,s})}{\sum_{s=1}^{R} b_{\mathrm{OPT}} \, (r_{a,g,s})}. \tag{85}$$

For CT, DCT, and DP, $u_P(r)$ is the realized profit on sequence $r$. For RCT, it is the exact conditional expected profit in (8). For DRCT, the conditional expected profit is estimated by averaging the realized profits of ten independent policy trajectories on each sequence. Equation (85) aggregates profits over replications before taking their ratio. Table 6 reports the resulting scores, giving equal weight to each instance and each concentration.

**Table 6.** Mean percentage of offline optimal profit by demand regime at $T = 2N$

| | **First phase** | | | | | |
|---|---|---|---|---|---|---|
| **Second phase** | **Uniform (U)** | | **Small (S)** | | **Large (L)** | |
| **Uniform (U)** | CT | 95.57 | CT | 86.29 | CT | 98.76 |
| | RCT | 95.43 | RCT | 87.81 | RCT | 98.62 |
| | DCT | 90.95 | DCT | 66.38 | DCT | 97.83 |
| | DRCT | 91.19 | DRCT | 67.29 | DRCT | 97.91 |
| | **DP** | **99.25** | **DP** | **94.20** | **DP** | **99.20** |
| **Small (S)** | **CT** | **96.78** | CT | 89.44 | **CT** | **98.03** |
| | RCT | 96.51 | **RCT** | **89.84** | RCT | 97.93 |
| | DCT | 94.61 | DCT | 84.82 | DCT | 97.24 |
| | DRCT | 94.80 | DRCT | 85.50 | DRCT | 97.36 |
| | DP | 94.18 | DP | 71.94 | DP | 95.99 |
| **Large (L)** | CT | 95.68 | CT | 85.90 | CT | 99.05 |
| | RCT | 95.70 | RCT | 88.67 | RCT | 99.03 |
| | DCT | 91.49 | DCT | 66.34 | DCT | 98.31 |
| | DRCT | 91.72 | DRCT | 67.36 | DRCT | 98.36 |
| | **DP** | **99.20** | **DP** | **96.00** | **DP** | **99.89** |
| **Overall means** | **CT 93.94%** | **RCT 94.39%** | **DCT 87.55%** | **DRCT 87.94%** | **DP 94.43%** | |

At $T = 2N$, RCT and DP average 94.39% and 94.43%. That small difference hides opposing responses to demand. In SS, DP earns 71.94% because unused larger compartments cannot serve the abundant small requests under its rule. RCT earns 89.84%. In LL the corresponding scores are 99.89% and 99.03%. When large requests are plentiful, reserving compartments exclusively for their own class costs little.

Both dynamic policies earn less on average than their static counterparts in all nine regimes. Averaged over the regimes, reoptimizing the thresholds after each acceptance reduces the mean score from 93.94% to 87.55% for CT and from 94.39% to 87.94% for RCT. Randomization improves the mean score of DCT by 0.39 pp.

## 6.4. Demand order and concentration

Reversing SL to LS preserves the distribution of aggregate request counts because the two phases are equally long. CT earns 85.90% of the offline optimal profit in SL and 98.03% in LS. The corresponding scores for RCT are 88.67% and 97.93%. The largest mean gain from randomizing fixed thresholds occurs in SL (2.77 pp), where small requests tend to precede large ones. This order resembles the saturated sequences in Theorem 2, which characterizes worst-case performance for a fixed threshold matrix.

To distinguish the effects of randomization and threshold re-optimization, four pairwise comparisons are conducted among the CT, RCT, DCT, and DRCT policies. For each instance and demand regime, paired differences in the percentage of offline optimal profit are averaged over the four concentration levels. Table 7 summarizes the mean differences across the nine demand regimes, together with pointwise 95% confidence intervals obtained from 10,000 bootstrap samples by resampling instances within each class-count group while preserving the pairing across policies and experimental settings.

**Table 7.** Mean paired differences across demand regimes at $T = 2N$

| Comparison | Mean (pp) | 95% bootstrap interval |
| --- | --- | --- |
| RCT − CT | 0.45 | [0.30, 0.62] |
| DCT − CT | −6.39 | [−7.50, −5.32] |
| DRCT − RCT | −6.45 | [−7.55, −5.40] |
| DRCT − DCT | 0.39 | [0.32, 0.47] |

As shown in Table 7, randomization improves the average performance of both static and dynamic threshold policies by 0.45 and 0.39 pp, respectively. In contrast, threshold re-optimization reduces the average performance of CT and RCT by 6.39 and 6.45 pp, respectively. All four confidence intervals exclude zero. The magnitude of these effects, however, varies considerably across demand regimes. Figure 5 illustrates the effects of randomization and threshold re-optimization separately for each regime. The corresponding numerical estimates and confidence intervals are reported in Table C.1 of Appendix C.

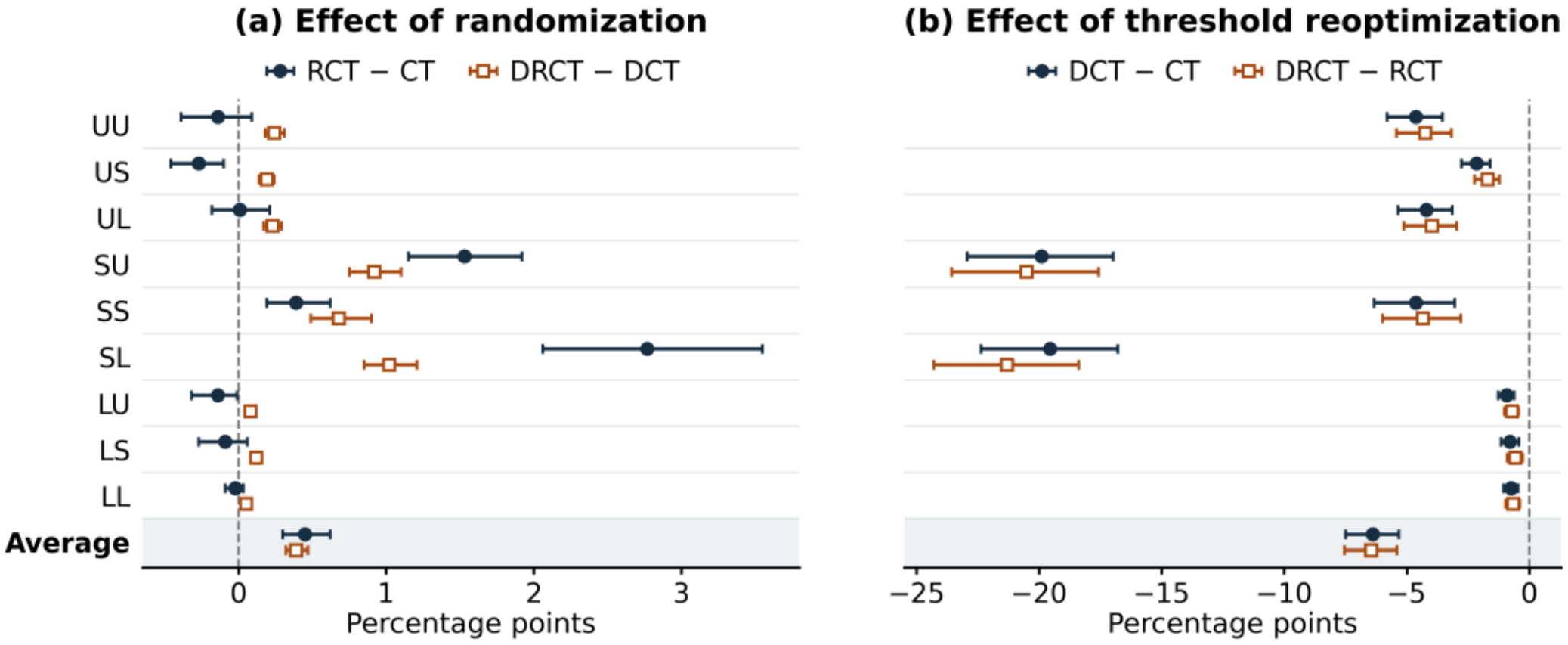

**Figure 5.** Mean paired differences by demand regime at $T = 2N$. Horizontal bars show pointwise 95% bootstrap intervals. The panels use different horizontal scales.

As illustrated in Figure 5(b), the adverse effect of threshold re-optimization is particularly pronounced when small requests predominate in the first phase. In SL, DCT and DRCT earn 19.56 and 21.31 pp less than CT and RCT, respectively. Reversing the demand order to LS reduces these differences to 0.79 and 0.57 pp, respectively. A similar reduction in performance is observed in SU, where DRCT trails RCT by 20.52 pp. Repeated threshold re-optimization based solely on the remaining capacities may allow more small requests to occupy higher resource classes, leaving fewer compatible resource units for subsequent, more profitable requests.

Demand concentration also influences the benefits of randomization. Averaged over the nine regimes at $T = 2N$, the improvement of RCT over CT increases from 0.06 pp at $\beta = 1$ to 0.83 pp at $\beta = 8$. Nevertheless, as illustrated in Figure 5(a), RCT earns 0.27 pp less than CT in US on average across concentration levels. Thus, a stronger competitive guarantee does not necessarily translate into higher expected profit under a particular demand distribution.

## 6.5. Arrival horizon

Table C.2 compares horizons of $2N$, $3N$, and $4N$ arrivals. The first phase contains $\lfloor T/2 \rfloor$ arrivals and the second contains $\lceil T/2 \rceil$. With a longer horizon, DP has more opportunities to fill each compartment with a parcel of its own size. At $\beta = 8$, its score increases from 89.77% at $2N$ to 93.15% at $4N$, whereas the RCT score decreases from 93.85% to 91.77%. At $\beta = 1$, DP already earns 98.17% at $2N$.

Across all horizons and concentrations, CT, RCT, DCT, DRCT, and DP earn 93.14%, 93.49%, 86.45%, 86.81%, and 95.93% of offline optimal profit, respectively. Both dynamic policies trail their static counterparts at every combination of horizon and concentration averaged over the nine regimes. Reserving each unit for a request of its own size is particularly effective when the horizon is long enough to generate sufficient demand in every class. With a shorter horizon and demand concentrated on small requests, this restriction can leave larger units unused.

# 7. Conclusion

The allocation of parcels to automated lockers illustrates a fundamental difficulty in online resource allocation. Accepting a request may generate an immediate profit while limiting the ability to accommodate more profitable requests in the future. This paper investigates the extent to which this trade-off can be managed through predetermined CT policies when resource compatibility is nested and request profits increase with request size.

An attractive feature of CT policies is that their implementation requires only the current occupancy of each resource class and a predetermined threshold matrix. The results establish that this simplicity entails no loss of competitive performance. An optimally designed deterministic CT policy performs as well in the worst case as any deterministic online algorithm, including those that base their decisions on the entire arrival history. Furthermore, the optimal randomized competitive ratio against an oblivious adversary can be attained through a single random selection among at most $k$ threshold matrices before arrivals begin. Thus, the benefits of randomization can be realized without introducing additional randomness into individual allocation decisions.

The results also provide insights into the design of resource flexibility. Although replacing a smaller compartment with a larger one expands the set of feasible assignments, it may reduce the fraction of the offline optimal profit that can be guaranteed. In particular, full flexibility, corresponding to classical single-leg revenue management, yields the lowest optimal randomized competitive ratio for fixed total capacity and request profits. However, individual increases in flexibility can improve this ratio. The computational experiments further indicate that the benefits of randomization depend on the order in which demand materializes. The largest mean improvement over deterministic CT policies occurs when smaller requests predominate early in the arrival horizon and larger requests predominate later.

Several extensions merit further investigation. Although Appendix A develops an exact MILP formulation for arbitrary positive request profits, the optimality of CT policies under more general profit structures warrants further study. Another promising direction concerns reusable resources and uncertainty. For example, in automated parcel locker systems, compartments become available again when customers collect their parcels. Uncertainty regarding pickup times introduces an additional consideration into allocation decisions, since accepting a parcel may affect both the amount and the duration of capacity available to subsequent requests. Investigating how such uncertainty affects optimal threshold policies and their competitive guarantees would extend the applicability of the present analysis. Extending the proposed online matching problem to incorporate other assumptions considered in the literature, such as the availability of partial information, provides another avenue for future research.

# Appendix A. Adversarial evaluation and decomposition

## A.1. When profits need not increase with size

Although the assumption of strictly increasing profits is natural in many applications, relaxing this assumption is of mathematical interest and may also accommodate certain specific applications in the hotel industry. For example, a hotel may earn more from a single room with a sea view than from a family room without one. Compatibility remains nested if larger rooms can accommodate smaller bookings and a sea view is not a booking requirement.

Under arbitrary positive profits, the assignment rules of Section 2 remain well defined. However, the characterization of worst-case arrival sequences established in Theorem 2 no longer holds in general. Let $\boldsymbol{c} = (0,1)$, $\boldsymbol{\pi} = (2,1)$, and $\theta_{1,2} = 1$. Each saturated sequence $(1)$, $(2)$, and $(1,2)$ yields a profit ratio of one, whereas the sequence $(2,1)$ yields a ratio of $1/2$. Accordingly, the general formulation developed below explicitly accounts for the order of accepted requests. Under strictly increasing profits, this formulation can be simplified to one based solely on request counts.

## A.2. Evaluating a fixed matrix with arbitrary positive profits

Consider a fixed threshold matrix $\Theta \in \mathcal{T}^{\mathrm{CT}}$ and an arbitrary arrival sequence with positive offline optimal profit. A rejection leaves every occupancy unchanged. Moreover, once a class becomes ineligible for a request of a given size, it remains ineligible for all subsequent requests of that size. Moving each rejected request to the end of the sequence therefore preserves all the decisions of the CT policy. The offline optimal profit also remains unchanged because the number of requests of each size is preserved.

Fix an offline optimal matching for the reordered sequence. Among the rejected requests, delete those that are absent from this matching. The matching remains feasible after the deletion, and removing requests cannot improve the offline optimum. Since the CT policy rejected all the deleted requests, its profit is unchanged as well.

Consequently, an adversarial sequence may be represented by an ordered sequence of at most $N$ accepted requests, followed by the rejected requests served in an offline optimal matching. For positions $s = 1, \ldots, N$, let $x_{s,i,j} = 1$ if a size-$i$ request is assigned to class $j$ at position $s$, and zero otherwise. Empty positions are skipped. Throughout this subsection, assignment indices satisfy $1 \leq i \leq j \leq k$. Define

$$u_{s,j} = \sum_{p<s} \sum_{h=1}^{j} x_{p,h,j}, \qquad f_i = \sum_{s=1}^{N} \sum_{j=i}^{k} x_{s,i,j}. \tag{A.1}$$

Here $u_{s,j}$ is the occupancy immediately before position $s$, and $f_i$ counts accepted requests of size $i$. Let $d_i$ count retained rejections of size $i$, and let $y_{i,j}$ count offline assignments. Define $P = \sum_i \pi_i f_i$ and $Q = \sum_{i \leq j} \pi_i y_{i,j}$. The occupancy at $s = N + 1$ is the final occupancy. Let $l_i$ count accepted size-$i$ requests omitted by the offline matching. The adversarial subproblem is

$$v(\Theta) = \min_{\boldsymbol{x},\boldsymbol{d},\boldsymbol{y},\boldsymbol{l}} \frac{P}{Q} \tag{A.2}$$

subject to:

$$\sum_{i \leq j} x_{s,i,j} \leq 1 \qquad 1 \leq s \leq N \tag{A.3}$$

$$x_{s,i,j} \in \{0,1\} \qquad 1 \leq s \leq N \tag{A.4}$$

$$x_{s,i,j} = 1 \Rightarrow u_{s,j} < \theta_{i,j} \qquad 1 \leq s \leq N \tag{A.5}$$

$$x_{s,i,j} = 1 \Rightarrow u_{s,h} \geq \theta_{i,h} \qquad i \leq h < j;\ 1 \leq s \leq N \tag{A.6}$$

$$d_i > 0 \Rightarrow u_{N+1,j} \geq \theta_{i,j} \qquad j \geq i \tag{A.7}$$

$$\sum_{j=i}^{k} y_{i,j} = f_i + d_i - \ell_i \qquad 1 \leq i \leq k \tag{A.8}$$

$$0 \leq \ell_i \leq f_i \qquad 1 \leq i \leq k \tag{A.9}$$

$$\sum_{i=1}^{j} y_{i,j} \leq c_j \qquad 1 \leq j \leq k \tag{A.10}$$

$$\sum_{i \leq j} y_{i,j} \geq 1 \tag{A.11}$$

$$d_i, \ell_i, y_{i,j} \in \mathbb{Z}_{\geq 0} \tag{A.12}$$

We show that $v(\Theta) = \mathrm{CR}(A_\Theta)$. For any feasible solution, read the occupied positions in increasing order of $s$ and append $d_i$ requests of each size $i$. Constraints (A.5) and (A.6) make the assigned class eligible and exclude every smaller compatible class. By induction on $s$, the policy therefore reproduces the prescribed assignments. Constraint (A.7) ensures that it rejects the entire suffix. Its profit is $P$, whereas (A.8)–(A.12) describe a feasible offline matching of profit $Q > 0$. Hence the ratio on this sequence is at most $P/Q$, implying $\mathrm{CR}(A_\Theta) \leq v(\Theta)$.

Conversely, applying the reordering and deletion argument to any admissible sequence gives a feasible solution with the same online and offline optimal profits. Indeed, the accepted prefix has length at most $N$, and every retained rejection belongs to the chosen offline matching. Taking the infimum over the original sequences yields $v(\Theta) \leq \mathrm{CR}(A_\Theta)$, proving the equality.

To obtain a mixed-integer linear formulation, first observe that $u_{s,j} < \theta_{i,j}$ is equivalent to $u_{s,j} \leq \theta_{i,j} - 1$ by integrality. Thus (A.5) and (A.6) can be written as indicator constraints. For (A.7), introduce a binary variable $e_i$ satisfying $e_i \leq d_i \leq C_i e_i$. This upper bound on $d_i$ is valid since the retained rejections of size $i$ must be matched offline.

To reformulate (A.2), minimize $\lambda$ subject to $0 \leq \lambda \leq 1$ and $P \leq \lambda Q$. An optimum with $\lambda \leq 1$ exists since an offline matching can reproduce the online assignments. Expand each integer $y_{i,j}$ in binary using its upper bound $c_j$. For a binary digit $\delta$, the inequalities $0 \leq w \leq \delta$, $w \leq \lambda$, and $w \geq \lambda + \delta - 1$ force $w = 0$ if $\delta = 0$ and $w = \lambda$ otherwise. Summing these auxiliary variables with the corresponding binary weights therefore gives the exact product $\lambda y_{i,j}$.

**Reusing an adversarial sequence.** A sequence obtained for one matrix also bounds the competitive ratio of every matrix that makes the same decisions on this sequence. We characterize these matrices through intervals for the individual thresholds.

Based on the adversarial formulation, a logic-based Benders decomposition method is developed for optimizing cumulative thresholds. An optimal adversarial solution at the current master matrix $\Theta'$ provides an upper bound on the competitive guarantee of every CT matrix reproducing its assignments and rejections. For each pair $i < j$, let $L_{i,j}$ be the largest value of $u_{s,j} + 1$ over assignments of size $i$ to class $j$.

Let $U_{i,j}$ be the smallest occupancy $u_{s,j}$ at which a size-$i$ request is assigned to a class above $j$, including $u_{N+1,j}$ in this minimum if $d_i > 0$. For empty sets, $L_{i,j}$ and $U_{i,j}$ are set to zero and $c_j$, respectively.

Suppose that $L_{i,j} \leq \theta_{i,j} \leq U_{i,j}$ for all $i < j$. If the assignments preceding position $s$ agree with those of the evaluated matrix, both policies have the same occupancies at $s$. The upper bounds rule out every smaller compatible class that was skipped, and the lower bound makes the recorded class eligible. For an assignment to the request’s own class, eligibility follows from the fixed diagonal. Induction therefore gives the same accepted prefix. The bounds involving the final occupancies ensure that all requests in the suffix are again rejected.

Adversarial evaluations are indexed by $m$, with bounds $L^m, U^m$ and objective value $v_m$. Integer thresholds are encoded by $\delta_{i,j,h} = \mathbf{1}\{\theta_{i,j} \geq h\}$ for $1 \leq h \leq c_j$, with $\delta_{i,j,0} = 1$ and $\delta_{i,j,c_j+1} = 0$. After $M$ evaluations, the logic-based Benders master is

$$max\ z \tag{A.13}$$

subject to:

$$\Theta \in \mathcal{T}^{\mathrm{CT}} \tag{A.14}$$

$$0 \leq z \leq 1 \tag{A.15}$$

$$\theta_{i,j} = \sum_{h=1}^{c_j} \delta_{i,j,h} \qquad i < j \tag{A.16}$$

$$\delta_{i,j,h} \geq \delta_{i,j,h+1} \qquad i < j;\ 1 \leq h \leq c_j \tag{A.17}$$

$$\delta_{i,j,h} \in \{0,1\}, \qquad i < j;\ 1 \leq h \leq c_j \tag{A.18}$$

$$z \leq v_m + (1 - v_m) \sum_{i<j} \left(1 - \delta_{i,j,L_{i,j}^m} + \delta_{i,j,U_{i,j}^m+1}\right) \qquad m = 1, \ldots, M \tag{A.19}$$

If all the recorded bounds hold, every term in the sum in (A.19) is zero. The new matrix then earns the same profit on the recorded sequence and cannot guarantee more than $v_m$. If any bound fails, the sum is at least one, so the right-hand side is at least one and the cut is redundant by (A.15). Thus the cut is valid for every matrix and tight at the one evaluated. Procedure A.1 uses these cuts to optimize the thresholds.

**Procedure A.1. Logic-based Benders decomposition under arbitrary positive profits**

**Input:** Capacities, profits and tolerance $\varepsilon \geq 0$.

**Output:** An incumbent CT matrix with the prescribed optimality tolerance.

**1:** Set $M = 0$, $\mathrm{LB} = 0$ and $\mathrm{UB} = 1$. Choose a tolerance $\varepsilon \geq 0$.

**2:** Solve (A.13)–(A.19) to optimality. Let $\Theta'$ be an optimal matrix and set $\mathrm{UB}$ equal to the master value. **If** an incumbent exists and $\mathrm{UB} - \mathrm{LB} \leq \varepsilon$, **return** it.

**3:** Solve (A.2)–(A.12) at $\Theta'$. **If** $v(\Theta') \geq \mathrm{LB}$, store $\Theta'$ as the incumbent and set $\mathrm{LB} = v(\Theta')$. **Return** the incumbent **if** $\mathrm{UB} - \mathrm{LB} \leq \varepsilon$.

**4:** Increase $M$ by one, set $v_M = v(\Theta')$, construct (A.19) from the optimal solution and **return** to Step 2.

To establish termination, observe that the master value is an upper bound on the best attainable guarantee, whereas the largest evaluated ratio is a lower bound. If a previously evaluated matrix were selected again, its own cut would bound the master value by its evaluated ratio and hence by the incumbent value. The stopping criterion would then hold before another evaluation was made. Since the set of admissible matrices is finite, Procedure A.1 terminates after finitely many evaluations and returns an optimal matrix when $\varepsilon = 0$.

## A.3. Count-based evaluation under increasing profits

Under strictly increasing profits, Theorem 2 permits a formulation in terms of request counts. For a fixed admissible CT matrix $\Theta$, let $n_i$ denote the number of size-$i$ requests, and let $x_{i,j}$ denote the number of size-$i$ requests assigned to class $j$ by the online policy. The online and offline counts for this size are $f_i$ and $a_i$, respectively. For arrivals in increasing size order, the subproblem is

$$\min\nolimits_{\boldsymbol{n},\boldsymbol{x},\boldsymbol{f},\boldsymbol{a}} \frac{\sum_{i=1}^{k} \pi_i f_i}{\sum_{i=1}^{k} \pi_i a_i} \tag{A.20}$$

subject to:

$$x_{i,i} = \min\left(n_i, c_i - \sum_{h=1}^{i-1} x_{h,i}\right) \qquad 1 \le i \le k \tag{A.21}$$

$$x_{i,j} = \min\left(n_i - \sum_{h=i}^{j-1} x_{i,h},\ \theta_{i,j} - \sum_{h=1}^{i-1} x_{h,j}\right) \qquad 1 \le i < j \le k \tag{A.22}$$

$$f_i = \sum_{j=i}^{k} x_{i,j} \qquad 1 \le i \le k \tag{A.23}$$

$$a_k = \min(n_k, c_k) \tag{A.24}$$

$$a_i = \min\left(n_i, C_i - \sum_{h=i+1}^{k} a_h\right) \qquad 1 \le i < k \tag{A.25}$$

$$0 \le n_i \le C_i \qquad 1 \le i \le k \tag{A.26}$$

$$\sum_{i=1}^{k} n_i \ge 1 \tag{A.27}$$

$$n_i, f_i, a_i, x_{i,j} \in \mathbb{Z}_{\ge 0} \tag{A.28}$$

Constraints (A.21)–(A.23) describe the allocation of each request block to successive compatible classes. Each minimum in (A.21)–(A.22) compares remaining demand with the difference between the threshold and current occupancy. Column monotonicity ensures that this difference is nonnegative. The offline assignments in (A.24)–(A.25) are determined in decreasing order of request size, consistently with Procedure 1. Constraints (A.26)–(A.28) exclude the empty input and bound each demand by its compatible capacity.

**Proposition A.1 (Validity of the count-based formulation).** Let $0 < \pi_1 < \cdots < \pi_k$. For every admissible CT matrix $\Theta \in \mathcal{T}^{\mathrm{CT}}$, let $v_{\mathrm{cnt}}(\Theta)$ denote the optimal value of (A.20)–(A.28). Then

$$v_{\mathrm{cnt}}(\Theta) = v(\Theta) = \mathrm{CR}(A_\Theta). \tag{A.29}$$

**Proof.** Let $n$ satisfy (A.26)–(A.28), and consider the sequence consisting of $n_i$ requests of size $i$ in nondecreasing order of size. When the block of size $i$ reaches class $j$, the number of assignments is the smaller of the remaining demand and the unused allowance under $\theta_{i,j}$. By induction over the blocks and the compatible classes within each block, (A.21)–(A.23) give exactly the assignments of the CT policy. Similarly, (A.24) and (A.25) implement Procedure 1 in decreasing order of size. Thus every feasible demand vector yields the actual profit ratio on an admissible sequence, and $v_{cnt}(\Theta) \geq \mathrm{CR}(A_\Theta)$.

Conversely, by Theorem 2, there exists a nonempty set $S$ whose saturated sequence attains $\mathrm{CR}(A_\Theta)$. Taking $n_i = C_i$ for $i \in S$ and $n_i = 0$ otherwise gives a feasible demand vector for this very sequence. Hence the reverse inequality holds as well. The equality with $v(\Theta)$ follows from Section A.2. ■

The fractional objective (A.20) and the minimum functions in (A.21), (A.22), and (A.24)–(A.25) admit standard MILP reformulations. Each relation of the form $x = \min(u, v)$, where $0 \leq u, v \leq H$, is represented using a binary selector $\delta$ by

$$x \leq u \tag{A.30}$$

$$x \leq v \tag{A.31}$$

$$x \geq u - H(1 - \delta) \tag{A.32}$$

$$x \geq v - H\delta \tag{A.33}$$

For the minima associated with size $i$, the choice $H = C_i$ suffices. To reformulate (A.20), minimize $\lambda \in [0,1]$ subject to $\sum_{i=1}^{k} \pi_i f_i \leq \lambda \sum_{i=1}^{k} \pi_i a_i$. Expanding the offline counts $a_i$ in binary and applying the product linearization in Section A.2 gives an exact MILP. Furthermore, Theorem 2 implies that the optimal value is unchanged if (A.26) and (A.27) are replaced by

$$n_i = C_i \eta_i \qquad 1 \leq i \leq k \tag{A.34}$$

$$\eta_i \in \{0,1\}, \qquad 1 \leq i \leq k \tag{A.35}$$

$$\sum_{i=1}^{k} \eta_i \geq 1 \tag{A.36}$$

**Scenario cuts.** The saturated demand restriction identifies the subset of blocks that a new cut must represent. The coefficients of the cut are independent of the incumbent matrix.

This restriction facilitates the construction of globally valid Benders cuts. Let $\mathcal{S}$ denote the collection of nonempty subsets of $\{1, \ldots, k\}$, and let $E(S)$ consist of consecutive pairs in the increasing list of elements of $S$ preceded by zero. For $0 \leq h < i \leq k$, define

$$F_{h,i}(\Theta) = \pi_i \sum_{j=i}^{k} \left(\theta_{i,j} - \theta_{h,j}\right), \qquad G_{h,i} = (\pi_i - \pi_h) C_i, \tag{A.37}$$

where $\theta_{0,j} = \pi_0 = 0$. On a saturated sequence $r_S$, each block raises the occupancy of every compatible class from its preceding threshold to its current one. The online and offline optimal profits are the sums of $F_{h,i}(\Theta)$ and $G_{h,i}$, respectively, over $E(S)$. Accordingly, given a collection $\mathcal{B} \subseteq \mathcal{S}$ of generated scenarios, the restricted master problem maximizes $z$ over $\Theta \in \mathcal{T}^{\mathrm{CT}}$ and $0 \leq z \leq 1$ as follows:

$$max\ z \tag{A.38}$$

subject to:

$$\sum_{(h,i) \in E(S)} F_{h,i}(\Theta) \geq z \sum_{(h,i) \in E(S)} G_{h,i} \qquad S \in \mathcal{B} \tag{A.39}$$

$$\Theta \in \mathcal{T}^{\mathrm{CT}} \tag{A.40}$$

$$0 \leq z \leq 1 \tag{A.41}$$

Each scenario inequality (A.39) holds for every admissible CT matrix. Unlike (A.19), it requires no binary encoding of thresholds. Procedure A.2 combines these inequalities with the count-based subproblem.

**Procedure A.2. Benders decomposition using the count-based adversarial formulation**

**Input:** Capacities, profits and tolerance $\varepsilon \geq 0$.

**Output:** An incumbent CT matrix with the prescribed optimality tolerance.

**1:** Initialize $\mathcal{B} = \emptyset$, $\mathrm{LB} = 0$ and $\mathrm{UB} = 1$. Choose a tolerance $\varepsilon \geq 0$.

**2:** Solve the restricted master (A.38)–(A.41) to optimality, obtain $(\Theta', z')$, and set $\mathrm{UB} = z'$. **If** an incumbent exists and $\mathrm{UB} - \mathrm{LB} \leq \varepsilon$, **return** it.

**3:** Solve (A.20)–(A.28), with the saturated demand restriction (A.34)–(A.36), at $\Theta'$. **If** $v_{\mathrm{cnt}}(\Theta') \geq \mathrm{LB}$, store $\Theta'$ as the incumbent and update $\mathrm{LB} = v_{\mathrm{cnt}}(\Theta')$. **Return** the incumbent **if** $\mathrm{UB} - \mathrm{LB} \leq \varepsilon$.

**4:** Recover $S' = \{i : \eta_i = 1\}$ from the optimal adversarial solution, set $\mathcal{B} \leftarrow \mathcal{B} \cup \{S'\}$, and **return** to Step 2.

By Proposition A.1, the subproblem evaluates the competitive ratio of the selected matrix exactly. Every inequality in (A.39) is valid, so the restricted master provides an upper bound. If the gap exceeds the prescribed tolerance, the minimizing scenario must violate the current master solution and cannot already belong to the master. Each such iteration therefore adds a distinct scenario. There are at most $2^k - 1$ scenarios, which proves finite termination and, for $\varepsilon = 0$, optimality. Alternatively, Proposition 1 permits the separation of violated path inequalities by a shortest-path calculation. The following theorem establishes the equivalence of the four formulations.

**Theorem A.1 (Equivalence of the formulations).** Let $0 < \pi_1 < \cdots < \pi_k$. The general master formulation (A.13)–(A.19) with all adversarial cuts, the competitive-guarantee constraint $z \leq v_{\mathrm{cnt}}(\Theta)$, the full scenario formulation (A.38)–(A.41) with $\mathcal{B} = \mathcal{S}$, and the compact MILP of Section 3.4 define identical feasible pairs $(\Theta, z)$ for $\Theta \in \mathcal{T}^{\mathrm{CT}}$ and $0 \leq z \leq 1$. The LP relaxations of the last two formulations have identical projections onto $(\Theta, z)$.

**Proof.** Fix an admissible integer matrix $\Theta$. As shown in Section A.2, every cut in (A.19) is valid, and a cut obtained by evaluating $\Theta$ is tight at this matrix. Hence the complete family of cuts imposes exactly $z \leq v(\Theta)$. By Proposition A.1, this is equivalent to $z \leq v_{c\mathrm{nt}}(\Theta)$.

By Theorem 2, restricting demand to (A.34)–(A.36) preserves the minimum in (A.20). Each feasible choice of the indicators corresponds to one nonempty set $S$. By (18), (19), and (A.37), the numerator and denominator for this choice are the sums of $F_{h,i}(\Theta)$ and $G_{h,i}$ over the arcs of $E_S$, respectively. Since the denominator is positive, requiring the ratio to be at least $z$ is equivalent to (A.39) for this set. Imposing the inequality for every $S$ establishes the equivalence of the first three formulations.

It remains to compare the full scenario formulation with the compact formulation. Suppose that $(\Theta, z)$ admits feasible potentials in (30)–(32). Summing (32) along the path associated with $S$ shows that its length is at least the potential at its last vertex, which is nonnegative by (31). Substituting (17) gives (A.39). Conversely, if (A.39) holds for every $S$, all paths starting at zero have nonnegative length. The shortest distances from zero then satisfy (30)–(32) by (20). This proves equivalence for integer matrices.

Neither direction of the last argument uses integrality of the thresholds. For every real matrix satisfying (2) and the zero entries below the diagonal, the same path inequalities are therefore necessary and sufficient for the existence of feasible potentials. Consequently, the two linear relaxations have identical projections onto $(\Theta, z)$. ■

# Appendix B. Worked examples and computational checks

## B.1. Five compartments

For the instance in Example 1, $\boldsymbol{c} = (1,3,1)$ and $\boldsymbol{\pi} = (100,200,400)$. Each digit in a path represents a complete block. For instance, path 13 consists of five small requests followed by one large request. Table

B.1 reports profits for the three equally likely matrices in (44), in the order of the cutoff vectors $(3,4,5)$, $(3,5,5)$, and $(4,5,5)$. The second matrix is the deterministic optimum of Section 3.3.

For path 123, matrix 1 places three small parcels and one medium parcel before receiving the large parcel. It earns $300 + 200 + 400 = 900$. Matrix 2 fills the last position with a second medium parcel and earns 700. Matrix 3 accepts four small parcels and a medium one, earning 600. Averaging these outcomes gives the fractional path profit because each block increment is affine in the matrix. The proof of Theorem 4 is needed to extend the guarantee to unsaturated orders.

**Table B.1.** Profits by matrix and expected ratio for five compartments

| Path | Matrix 1 | Matrix 2 | Matrix 3 | Mean | Offline | Ratio |
| --- | --- | --- | --- | --- | --- | --- |
| 1 | 300 | 300 | 400 | 1,000/3 | 500 | 0.6667 |
| 2 | 600 | 800 | 800 | 2,200/3 | 800 | 0.9167 |
| 3 | 400 | 400 | 400 | 400 | 400 | 1.0000 |
| 12 | 500 | 700 | 600 | 600 | 900 | 0.6667 |
| 13 | 700 | 700 | 800 | 2,200/3 | 800 | 0.9167 |
| 23 | 1,000 | 800 | 800 | 2,600/3 | 1,000 | 0.8667 |
| 123 | 900 | 700 | 600 | 2,200/3 | 1,100 | 0.6667 |

## B.2. Five seats

In Example 2, each block consists of five arrivals. Table B.2 reports the profits for the three booking-limit vectors in the order given in Section 5.1. Their probabilities are $1/4$, $1/4$, and $1/2$, respectively. The third vector attains the optimal deterministic guarantee.

**Table B.2.** Profits by booking-limit vector and expected ratio for five seats

| Path | Vector 1 | Vector 2 | Vector 3 | Mean | Offline | Ratio |
| --- | --- | --- | --- | --- | --- | --- |
| 1 | 200 | 200 | 300 | 250 | 500 | 0.5000 |
| 2 | 600 | 800 | 800 | 750 | 1,000 | 0.7500 |
| 3 | 2,000 | 2,000 | 2,000 | 2,000 | 2,000 | 1.0000 |
| 12 | 400 | 600 | 500 | 500 | 1,000 | 0.5000 |
| 13 | 1,400 | 1,400 | 1,100 | 1,250 | 2,000 | 0.6250 |
| 23 | 1,400 | 1,200 | 1,200 | 1,250 | 2,000 | 0.6250 |
| 123 | 1,200 | 1,000 | 900 | 1,000 | 2,000 | 0.5000 |

On path 23, a second booking limit of three yields $3(200) + 2(400) = 1,400$, whereas a limit of four yields 1,200. The expected revenue is 1,250. Vector 3 attains its minimum ratio of 0.45 on path 123. The minimum expected ratio is 0.50 on paths 1, 12, and 123.

## B.3. Verification over all orders

We evaluated every sequence in $\mathcal{R}$ from (35) for 365 instances. The instances pair all capacity vectors satisfying $1 \leq N \leq 3$ for $k \leq 3$ or $1 \leq N \leq 2$ for $k = 4$ with all strictly increasing profit vectors drawn from $\{1,2,3,4,5\}$. For enumeration purposes, capacity vectors with trailing zero-capacity classes are retained. Such classes are omitted when evaluating (9) and constructing the corresponding optimal randomized policies, as described in Section 2.1. Procedure 1 gives the offline optimal profit for each sequence. For all 1,360 instance–matrix pairs, the minimum ratios over all orders and over saturated sequences agreed, and the smallest distance to a nonzero vertex in (20) was zero at that ratio. Across 142,535 instance–sequence pairs, exact arithmetic confirmed a worst-case expected ratio of $U$ for each constructed distribution. The median time over 11 exhaustive passes was 1.626 seconds. An independent implementation reproduced all 100 benchmark distributions. Table B.3 includes the time to compute all probabilities. Once a matrix is selected, processing requests requires no further probability calculations.

**Table B.3.** Full distribution construction times in microseconds

| Classes | Instances | Mean | Median | Maximum | Matrices |
|---|---|---|---|---|---|
| 2 | 25 | 11.529 | 12.359 | 15.061 | 2 |
| 3 | 25 | 19.635 | 20.383 | 25.299 | 3 |
| 4 | 25 | 35.925 | 38.063 | 47.945 | 4 |
| 5 | 25 | 56.737 | 60.441 | 77.489 | 5 |

**Table C.1.** Mean paired differences and pointwise 95% bootstrap intervals (pp)

| Phases | RCT − CT | DCT − CT | DRCT − RCT | DRCT − DCT |
|---|---|---|---|---|
| UU | −0.14<br>[−0.39, 0.09] | −4.62<br>[−5.81, −3.55] | −4.24<br>[−5.43, −3.19] | 0.24<br>[0.18, 0.31] |
| US | −0.27<br>[−0.46, −0.10] | −2.16<br>[−2.77, −1.61] | −1.71<br>[−2.23, −1.23] | 0.19<br>[0.14, 0.24] |
| UL | 0.01<br>[−0.18, 0.21] | −4.19<br>[−5.35, −3.15] | −3.98<br>[−5.13, −2.96] | 0.23<br>[0.17, 0.29] |
| SU | 1.53<br>[1.15, 1.92] | −19.91<br>[−22.95, −16.99] | −20.52<br>[−23.58, −17.58] | 0.92<br>[0.75, 1.10] |
| SS | 0.39<br>[0.19, 0.62] | −4.62<br>[−6.33, −3.05] | −4.34<br>[−5.99, −2.80] | 0.68<br>[0.49, 0.90] |
| SL | 2.77<br>[2.06, 3.55] | −19.56<br>[−22.38, −16.80] | −21.31<br>[−24.31, −18.39] | 1.02<br>[0.85, 1.21] |
| LU | −0.14<br>[−0.32, −0.01] | −0.93<br>[−1.27, −0.62] | −0.71<br>[−1.03, −0.45] | 0.08<br>[0.06, 0.10] |
| LS | −0.09<br>[−0.27, 0.06] | −0.79<br>[−1.16, −0.43] | −0.57<br>[−0.90, −0.27] | 0.12<br>[0.09, 0.15] |
| LL | −0.02<br>[−0.09, 0.03] | −0.74<br>[−1.06, −0.46] | −0.66<br>[−0.98, −0.40] | 0.05<br>[0.03, 0.07] |
| **Average** | **0.45**<br>**[0.30, 0.62]** | **−6.39**<br>**[−7.50, −5.32]** | **−6.45**<br>**[−7.55, −5.40]** | **0.39**<br>**[0.32, 0.47]** |

# Appendix C. Supplementary numerical results

## C.1. Paired policy comparisons

For each instance and regime, we compute paired differences between the policy scores in (85) at $T = 2N$ and average the differences over the four concentrations. The overall comparison also averages over the nine regimes. Each of the 10,000 bootstrap samples is obtained by resampling instances with replacement within each class-count group. Keeping all scores for a sampled instance together preserves the pairing across policies and settings. The first letter gives the first phase. U denotes uniform demand, S favors small requests and L favors large requests. Differences use the original scores before rounding. The intervals are pointwise and do not provide simultaneous coverage across the table. Resampling measures variation across benchmark instances, conditional on the simulated scores.

## C.2. Horizon and concentration

For each combination of $T$ and $\beta$, Table C.2 gives the mean over the nine regimes and 100 benchmark instances, with equal weights. The first phase contains $\lfloor T/2 \rfloor$ arrivals and the second contains the remainder. Larger values of $\beta$ concentrate demand on smaller or larger sizes under the corresponding distributions in (83) and leave uniform demand unchanged. DP denotes the policy derived from the infinite-horizon value function in (84). All five policies are evaluated on the same finite arrival sequences. For RCT, the profit on each sequence is averaged exactly over the distribution of threshold matrices in (8). For DRCT, the corresponding estimate is the mean profit over ten independent policy trajectories per sequence.

**Table C.2.** Mean percentage of offline profit by horizon and concentration

| Horizon | β | CT | RCT | DCT | DRCT | DP |
| --- | --- | --- | --- | --- | --- | --- |
| 2N | 1 | 95.09 | 95.15 | 89.53 | 89.81 | 98.17 |
| 2N | 2 | 94.28 | 94.61 | 87.79 | 88.17 | 96.32 |
| 2N | 4 | 93.38 | 93.97 | 86.23 | 86.69 | 93.46 |
| 2N | 8 | 93.02 | 93.85 | 86.66 | 87.10 | 89.77 |
| 3N | 1 | 94.33 | 94.39 | 88.82 | 89.08 | 99.53 |
| 3N | 2 | 93.28 | 93.57 | 86.68 | 87.02 | 98.05 |
| 3N | 4 | 92.03 | 92.41 | 84.40 | 84.81 | 95.61 |
| 3N | 8 | 92.12 | 92.71 | 84.59 | 85.00 | 92.16 |
| 4N | 1 | 94.16 | 94.23 | 88.71 | 88.97 | 99.85 |
| 4N | 2 | 93.00 | 93.31 | 86.42 | 86.75 | 98.66 |
| 4N | 4 | 91.55 | 91.88 | 83.88 | 84.29 | 96.41 |
| 4N | 8 | 91.39 | 91.77 | 83.66 | 84.06 | 93.15 |
| **Average** | — | **93.14** | **93.49** | **86.45** | **86.81** | **95.93** |